\documentclass{techmech}

\usepackage{subcaption}
\usepackage{hyperref}

\DeclareMathOperator{\inter}{\mathrm{int}}
\DeclareMathOperator*{\argmin}{\mathrm{ArgMin}}

\title{Alternating Minimization in Constitutive Modeling: From Discretized Updates to Continuous Laws}
\author{%
Petr Pelech\textsuperscript{1}\!, 
David Hruška\textsuperscript{2}\!,
Miroslav Frost\textsuperscript{3}\!, 
Petr Sedlák\textsuperscript{3}\!,  and 
Barbora Benešová\textsuperscript{1}
}
\renewcommand{\tmauthorlist}{P. Pelech, D. Hruška, M. Frost, P. Sedlák, and B. Benešová}
\affil{\small%
\textsuperscript{1} Charles University, Faculty of Mathematics and Physics, Sokolovská 49/83, 186 75 Prague, Czechia\newline
\textsuperscript{2} Institute of Physics of the Czech Academy of Sciences, Na Slovance 1999/2, 182 00 Prague, Czechia\newline 
\textsuperscript{3} Institute of Thermomechanics, Czech Academy of Sciences, Dolej\v{s}kova 1402/5, 18200 Prague, Czechia
}
\renewcommand{\corremail}{mfrost@it.cas.cz}
\renewcommand{\tmkeywords}{
Generalized standard material, minimizing movements, staggered minimization scheme, effective dissipation potential, constraint reaction

}
\renewcommand{\tmabstract}{
Numerical schemes based on time-incremental minimization are often used to model generalized standard materials. Such a scheme can update all internal variables jointly, as in the joint minimization scheme (JMS), or in alternating blocks, as in the alternating minimization scheme (AMS). Besides its numerical advantages, the AMS can by itself build necessary physical requirements into the discrete model. A prominent example is the interaction between martensitic transformation and plastic deformation in shape memory alloys (SMAs). To isolate how the AMS influences the physics, we use a simplified model with quadratic energy and dissipation and focus on the constraints imposed on the internal variables. We characterize the time-continuous limit of the AMS and show how it differs from that of the JMS. In such cases, the choice between the JMS and the AMS is not merely a numerical detail but part of the model itself.
}
\begin{document}

\pagestyle{scrheadings} 
\maketitle


\section{Introduction}

Many solid materials can be modeled within the framework of \emph{generalized standard materials} (GSM) pioneered by \cite{HAL-NGU}. In this framework, the constitutive response is described by two scalar functions -- the stored energy and the dissipation potential, from which the corresponding conservative and dissipative forces are derived. The framework complies with general thermodynamic concepts, cf. \cite{HAC-FIS, FIS-PET-14}, and its two-scalar-function backbone is also shared by other approaches, e.g., \cite{ZIE, HOU-PUZ-07, Miehe2002, PET-03}.

Classic examples of generalized standard materials include the Kelvin--Voigt viscoelastic solid or the von Mises elastoplastic solid, \cite{MAU-MUS-94b, Hackl1997}. Nevertheless, the framework also allows us to describe materials with a more complex internal structure \cite{EIN-CBM-07b} or with several interacting physical processes \cite{SED-FRO-IJOP, ROL-AMO-22, NGU-NGU-25}. It is in these materials that its strength becomes particularly apparent: instead of prescribing each constitutive force separately, one prescribes the energy and dissipation potentials in terms of suitable state variables. The additional variables describing the material's internal state are usually called \emph{internal variables}; they provide desirable flexibility for describing various processes, cf. \cite{HOR-BAM-10}.

Even though the energy and dissipation potential form the core of the modeling in the GSM framework, the question of \emph{how to derive the corresponding balance laws} from these functions can be surprisingly difficult. This becomes particularly relevant when we want to express a certain \emph{independence of initiation} principle: for some processes it is important to ensure that they evolve according to their own driving mechanism, rather than start merely because their evolution would facilitate another process. 

As we show below, this \emph{independence of initiation} is most naturally encoded at the level of discrete time steps. Then, once we are given the loading and the previous state, the current internal variables are determined by a suitable \emph{minimization problem} involving the energy and the dissipation potential. In the usual \emph{joint minimization}, all internal variables are varied simultaneously. As our model example below illustrates, this permits coordinated changes that contradict the independence of initiation principle.
 
One way to avoid undesired interference between processes is to break the minimization problem into several subproblems representing the independent processes and solve them in a staggered manner. Staggered solution schemes are not uncommon in modeling multiple material processes \cite{Miehe2010, Storvik2021, Friedlein2026}, where they are usually employed to reduce computational complexity. Here, however, the \emph{alternating minimization procedure is part of the constitutive prescription}. Its purpose is to encode the independence of initiation and we thus expect that it will correspond to a different evolution, even as the time step tends to zero. 

A staggered constitutive update of this kind has been proposed for \emph{NiTi} shape memory alloys in \cite{HEL-SED-19}. The characteristic response of this material is related to a solid-to-solid phase transformation between two phases appearing in this material: the \emph{austenite} and \emph{martensite} phases. At the phenomenological level, the phase composition can be described by an internal variable corresponding to the \emph{volume fraction of martensite}. Energy and dissipation potentials can then be used to describe the transformation and its coupling to the mechanical response; see, e.g., \cite{SED-FRO-IJOP, FRO-BEN-MMS, FRO-BEN-IJSS}. In recent years, the combination of martensitic transformation and plastic deformation has been investigated; see \cite{SIT-SED-18, KWINKS}. From a modeling point of view, the following observation is particularly interesting: Plastic yielding is easier to initiate in martensite and requires a very high driving force in austenite. This suggests that, in order to relax the material by plastic deformation,
the martensitic transformation could be triggered more readily.
Nevertheless, experimental reality shows that \emph{the initiation of the martensitic transformation is
not altered by the related plastic yielding}, so that the martensitic transformation can only be triggered if its own transformation criteria are met. Let us also note that although subsequent plastic deformation depends on martensite transformation, the process differs from the classical transformation-induced plasticity known from \cite{Greenwood1965} or \cite{Magee1966}, and conventional modeling approaches fail. Using the alternating minimization scheme, numerical calculations based on \cite{HEL-SED-19} closely match experiments. However, understanding to which \emph{continuous constitutive evolution laws} such a scheme corresponds remains an open and surprisingly non-trivial question.

In this contribution, we want to highlight the role of \emph{constraints} on the internal variables when the passage from the time-incremental algorithm to a continuous system is considered. To this end, we consider a deliberately simplified system with only two scalar variables, a quadratic dissipation potential, and a constraint on their difference. This simplified system does not model NiTi or any other material, but it retains the constraint structure crucial for modeling the effects investigated in \cite{HEL-SED-19}. By leaving aside the remaining constitutive ingredients, we isolate exactly the role of constraints in interplay with the selected minimization update rule.

The article is structured as follows. Section~\ref{sec:incremental-minimization} introduces the constitutive setting and the joint and alternating incremental updates. Section~\ref{sec:toy-problem} illustrates their different boundary responses in a two-variable model. Sections~\ref{sec:theorems} and \ref{sec:proof} develop the general setting and analyze the limiting evolutions, respectively. Finally, Section~\ref{sec:conclusions} sketches some implications for modeling of shape memory alloys and provides prospective research directions.

\section{GSM Framework and Time-incremental minimization}
\label{sec:incremental-minimization}

\subsection{Modeling within the GSM Framework}

Formulating a material model within the GSM framework starts with the following three steps:

\begin{enumerate}
\item {\bf Select appropriate state/internal variables for the model}:
The current material state is described by suitable state variables, including the small-strain tensor $\tenb{\varepsilon}$ in the small-strain regime. In order to capture more complex material responses, we also introduce \emph{additional} internal variables. The latter account for phenomena that cannot be resolved in detail on the current modeling scale (such as microscopic phenomena) but manifest themselves, e.g., through dissipation. For SMAs and \emph{NiTi}, which form our motivation here, the standard choice is to introduce the volume fraction of martensite as well as the transformation strain or even the plastic strains.

For this contribution, it is important that the values of the internal variables are typically \emph{constrained}. In particular, the volume fraction is always found in $[0,1]$.

\item {\bf Select an appropriate free energy}: We prescribe the Helmholtz free energy such that its functional derivative with respect to the small strain tensor gives the Cauchy stress. In the small strain regime, Helmholtz free energy canonically has a quadratic elastic contribution and may contain further terms such as chemical energy or terms corresponding to, e.g., hardening or localization.

\item {\bf Select an appropriate dissipation mechanism}: The dissipative behavior of the material is modeled by prescribing a dissipation potential $R$. Finding its suitable form replaces the definition of yield functions or yield surfaces in cases of rate-independent processes, or the viscous stresses in the case of rate-dependent behavior; these are then determined by the functional derivative of $R$ with respect to the rates of the internal variables. The advantage of this approach is that we have to specify only a single scalar function with a clear physical meaning, which facilitates the modeling and might give more insight.
\end{enumerate}

Throughout this paper, we consider the \emph{local constitutive update for a given strain evolution} $t\mapsto\tenb{\varepsilon}(t)\in\mathcal{R}^{k\times k}$; it may be prescribed directly or supplied by a global mechanical problem. The unknowns are therefore the internal variables $\tena{q}\in\mathcal{R}^m$. We prescribe $E(\tenb{\varepsilon},\tena{q})$ and a convex, non-negative dissipation potential $R(\dot{\tena{q}})$ with $R(\tena{0})=0$. Although dissipation may also depend on the state, we omit this dependence to focus on the role of constraints.

The evolution law for the internal variables is often written as a \emph{force balance between the conservative and dissipative forces}
in the form of differential inclusion 
\begin{align} \label{eq:intro-gradient-flow}
    0\in\partial_{\dot{\tena{q}}}R(\dot{\tena{q}}(t))
    +\partial_{\tena{q}}E(\tenb{\varepsilon}(t),\tena{q}(t)).
\end{align}
It is useful to reformulate  \eqref{eq:intro-gradient-flow} by introducing an additional variable $ \tena{\xi}$ that corresponds to the conservative force in a given time instant. Thus, the variables of the system become $t \mapsto (\tena{q}(t), \tena{\xi}(t))$ and \eqref{eq:intro-gradient-flow} is rewritten as
\begin{align} \label{eq:intro-force-bal}
    \tena{\xi}(t)
    \in
    \partial_{\tena{q}}E(\tenb{\varepsilon}(t),\tena{q}(t)), \qquad  -\tena{\xi}(t) \in \partial_{\dot{\tena{q}}} R(\dot{\tena{q}}(t)) .
\end{align}

We use subdifferentials $\partial$  in \eqref{eq:intro-gradient-flow} and \eqref{eq:intro-force-bal} because both the energy and the dissipation potential may be non-smooth. Two sources of non-smoothness are important from a modeling point of view:

\begin{enumerate}
    \item The \textbf{energy function} $E$ is non-smooth because of the constraints imposed on the internal variables. This means that the energy is of the form
    \begin{align*}
        E(\tenb{\varepsilon}(t), \tena{q})
        =
        e(\tenb{\varepsilon}(t), \tena{q})
        +
        I_K(\tena{q}),\qquad \tena{q}\in\mathcal R^{m}
    \end{align*}
    where
    $e: \mathcal{R}^{k \times k} \times \mathcal{R}^m \to \mathcal{R}$ is differentiable and
    \begin{align*}
        I_K(\tena{q})
        =
        \begin{cases}
            0 & \text{if $\tena{q} \in K$,} \\
            +\infty &\text{otherwise},
        \end{cases}
    \end{align*}
    is the indicator function of the closed convex set $K \subset \mathcal{R}^m$ to which the internal variables are constrained. Therefore, the (sub)derivatives of the energy contain \emph{Lagrange multipliers} $\lambda \geq 0$ that represent the constraint reaction forcing the states to stay in the admissible domain so that 
    \begin{align*}
        \tena{\xi} \in \partial_{\tena{q}}E(\tenb{\varepsilon}(t),\tena{q})
        \quad
        \Longleftrightarrow
        \quad
        \tena{\xi}
        =
        \mathrm{D}_{\tena{q}}
        e(\tenb{\varepsilon}(t),\tena{q})
        +
        \lambda \tena{n},
    \end{align*}
    where $\tena{n}$ is an outward unit normal vector
    to $\partial K$; in $\inter K$ the normal can be chosen arbitrarily as $\lambda = 0$.

    Let us stress that it is not a \emph{generic non-smoothness} of the energy $E$ above (recall that $e$ is smooth) that causes the effects studied in this work but the \emph{presence of constraints per se}. 

    \item  \textbf{Activation thresholds in the dissipation.} A non-smooth dissipation potential can describe processes that remain inactive until their driving force reaches a critical threshold. This is a distinct source of non-smoothness from the one stemming from the constraints appearing in the energy via an indicator function.
\end{enumerate}    

As highlighted above, we focus on constraints coupling the internal variables and therefore we choose a quadratic dissipation potential, without an activation threshold whence remove the second source of non-smoothness while retaining the first.

\subsection{Time-incremental Joint Minimization}

A standard approximation of the constitutive evolution \eqref{eq:intro-gradient-flow} is \emph{time-incremental minimization}, also known as the \emph{minimizing movements} approach. Its origins go back to De Giorgi; see \cite{DeGiorgi1993,AGS2008}. Variational time discretizations of doubly nonlinear evolution equations and rate-independent systems are discussed in \cite{MRS2013} and \cite{MIE-ROU-Book}, respectively.

We briefly introduce this algorithm:
Let $0=t_0<t_1<\cdots<t_N=T$
be a uniform partition with step size $\tau=T/N$,
and let $\tena{q}^0$ be an admissible initial state.
Given $\tena{q}^{n-1}_\tau$,
we set
$\tenb{\varepsilon}^n_\tau=\tenb{\varepsilon}(t_n)$
and define the next state by
\begin{align}
    \label{eq:intro-jms}
    \tena{q}^n_\tau \in \argmin_{\tena{q}}
    \left\{
        \tau R
        \left(
            \frac{\tena{q}-\tena{q}^{n-1}_\tau}{\tau}
        \right)
        +
        E(\tenb{\varepsilon}^n_\tau,\tena{q})
    \right\}.
\end{align}
The new state wants to minimize the energy,
but cannot move directly to a minimum
as the distance from the previous state is penalized
by the dissipation potential $R$.
Thanks to the presence of the indicator function
$I_K$ in the energy $E$ we automatically have
$\tena{q}^n_\tau \in K$.

Under the usual convex subdifferential sum rule
\cite{Rockafellar1970},
the optimality condition for \eqref{eq:intro-jms} reads
\begin{align} \label{eq:intro-jms-el}
    0
    \in
    \partial_{\dot{\tena{q}}} R
    \left(
        \frac{\tena{q}^n_\tau-\tena{q}^{n-1}_\tau}{\tau}
    \right)
    +
    \partial_{\tena{q}}E(\tenb{\varepsilon}^n_\tau,\tena{q}^n_\tau),
\end{align}
which means there exists a driving force $\tena{\xi}^n_\tau$
such that
\begin{align*}
    -\tena{\xi}^n_\tau
    \in
    \partial_{\dot{\tena{q}}}
    R
    \left(
        \frac{\tena{q}^n_\tau - \tena{q}^{n-1}_\tau}{\tau}
    \right),
    \quad
    \tena{\xi}^n_\tau
    \in
    \partial_{\tena{q}}
    E(\tenb{\varepsilon}^n_\tau, \tena{q}^n_\tau).
\end{align*}
This is an implicit Euler approximation of \eqref{eq:intro-force-bal}.
We refer to \eqref{eq:intro-jms} as the \emph{joint minimization scheme} (JMS), since all components of the state $\tena{q} \in \mathcal{R}^m$ are varied simultaneously to reach the minimum of the cost functional.

\subsection{Alternating Minimization}
\label{subsec:intro-ams}

For simplicity, let assume $\tena{q}=(q_1,q_2) \in \mathcal{R}^2$;
the general case is treated in later sections.
We now prescribe a different incremental constitutive rule \emph{consisting of two steps}: first update $q_1$ while holding $q_2$ fixed, and then update $q_2$ using the new value of $q_1$. The resulting algorithm reads
\begin{align}
    \label{eq:intro-ams-coord1}
    q_{\tau, 1}^n
    &\in
    \argmin_{q_1}
    \left\{
        \tau R
        \left(
            \frac{q_1-q^{n-1}_{\tau,1}}{\tau},0
        \right)
        +
        E(\tenb{\varepsilon}^{n}_\tau,q_1,q^{n-1}_{\tau,2})
    \right\}, \\
    \label{eq:intro-ams-coord2}
    q_{\tau,2}^n
    &\in
    \argmin_{q_2}
    \left\{
        \tau R
        \left(
            0,\frac{q_2-q_{\tau,2}^{n-1}}{\tau}
        \right)
        +
        E(\tenb{\varepsilon}^n_\tau,q_{\tau,1}^n,q_2)
    \right\},
\end{align}
where again thanks to the indicator function $I_K$
in the energy $E$ we have
$(q_{\tau,1}^n,q_{\tau,2}^{n-1})\in K$
and $(q_{\tau,1}^n,q_{\tau,2}^n)\in K$.
We refer to
\eqref{eq:intro-ams-coord1}--\eqref{eq:intro-ams-coord2} as the \emph{alternating minimization scheme} (AMS).

Introducing the \textit{alternating dissipation potentials} $R_A$ and $R_B$ used in each of the two steps respectively:
\begin{align} \label{eq:intro-R1R2}
    R_A(\dot{q}_1,\dot{q}_2)
    =
    R(\dot{q}_1,0) + I_{\{0\}}(\dot{q}_2),
    \quad
    R_B(\dot{q}_1,\dot{q}_2)
    =
    I_{\{0\}}(\dot{q}_1) + R(0,\dot{q}_2),
\end{align}
we may rewrite the problem into
\begin{align}
    \label{eq:intro-ams-first}
    \tena{q}^{n-1/2}_\tau
    &\in
    \argmin_{\tena{q}}
    \left\{
        \tau R_A
        \left(
            \frac{\tena{q}-\tena{q}^{n-1}_\tau}{\tau}
        \right)
        +
        E(\tenb{\varepsilon}^n_\tau,\tena{q})
    \right\}, \\
    \label{eq:intro-ams-second}
    \tena{q}^{n}_\tau
    &\in
    \argmin_{\tena{q}}
    \left\{
        \tau R_B
        \left(
            \frac{\tena{q}-\tena{q}^{n-1/2}_\tau}{\tau}
        \right)
        +
        E(\tenb{\varepsilon}^n_\tau,\tena{q})
    \right\},
\end{align}
so that  $\tena{q}^{n-1/2}_\tau = (q_{\tau,1}^n,q_{\tau,2}^{n-1})\in K$
and $\tena{q}^n_\tau = (q_{\tau,1}^n,q_{\tau,2}^n)\in K$. Notice that equations \eqref{eq:intro-ams-first}--\eqref{eq:intro-ams-second} express the same update as \eqref{eq:intro-ams-coord1}--\eqref{eq:intro-ams-coord2} because we are using dissipation potentials that enforce a zero rate in the inactive component.

Similarly as in the case of JMS, the first-order optimality conditions for
\eqref{eq:intro-ams-first} and \eqref{eq:intro-ams-second} read as
\begin{align} \label{eq:intro-ams-el}
    0
    &\in
    \partial_{\dot{\tena{q}}} R_A
    \left(
        \frac{\tena{q}^{n-1/2}_\tau-\tena{q}^{n-1}_\tau}{\tau}
    \right)
    +
    \partial_{\tena{q}}E(\tenb{\varepsilon}^n_\tau,\tena{q}^{n-1/2}_\tau), \\
    0
    &\in
    \partial_{\dot{\tena{q}}} R_B
    \left(
        \frac{\tena{q}^n_\tau-\tena{q}^{n-1/2}_\tau}{\tau}
    \right)
    +
    \partial_{\tena{q}}E(\tenb{\varepsilon}^n_\tau,\tena{q}^n_\tau),
\end{align}
which means there exist driving forces
$\tena{\xi}^{n-1/2}_\tau$ and $\tena{\xi}^n_\tau$
such that
\begin{align*}
    -\tena{\xi}^{n-1/2}_\tau
    \in
    \partial_{\dot{\tena{q}}}
    R_A
    \left(\frac{\tena{q}^{n-1/2}_\tau {-} \tena{q}^{n-1}_\tau}{\tau}\right), \ 
    \tena{\xi}^{n-1/2}_\tau
    \in
    \partial_{\tena{q}}
    E(\tenb{\varepsilon}^n_\tau, \tena{q}^{n-1/2}_\tau), \quad \text{and} \quad 
    -\tena{\xi}^n_\tau
    \in
    \partial_{\dot{\tena{q}}}
    R_B\left(\frac{\tena{q}^n_\tau {-} \tena{q}^{n-1/2}_\tau}{\tau}\right),\ 
    \tena{\xi}^n_\tau
    \in
    \partial_{\tena{q}}
    E(\tenb{\varepsilon}^n_\tau, \tena{q}^n_\tau).
\end{align*}

The two main reasons for using the AMS lie in:
\begin{enumerate}
    \item \textbf{Numerics:} Each minimization problem involves fewer unknowns than the joint problem and may therefore be simpler to solve. In this case, of course, the aim is to reproduce the same continuous evolutions as the joint minimization.
    To this end we refer for example to \cite{Ausl71MNDM, BerTsi89PDCN, ABRS10PAMP, BoSaTe14PALM, CleMaa11TPFG, ZaNeIc24TKPF}.
    
    \item \textbf{Physics:} The order and separation of the updates can encode a constitutive assumption about the interaction of processes. Indeed, in the case of our motivating example of martensitic transformation in NiTi, we may want to distinguish between the forward transformation (from austenite to martensite) and the reverse transformation (from martensite to austenite), because the dissipative mechanisms may differ in the forward and reverse transformations. 

A convenient description uses cumulative variables $\lambda_{\rm fw}$ and $\lambda_{\rm rev}$ for the amounts of martensite formed and removed. These variables are non-negative and non-decreasing, but may individually exceed one over repeated cycles. Their difference is the current martensite volume fraction, $\lambda=\lambda_{\rm fw}-\lambda_{\rm rev}$, which must remain in $[0,1]$. 
    \begin{align} 
    \label{eq:vol-frac-NiTi}
        \lambda=\lambda_{\rm fw}-\lambda_{\rm rev},
        \qquad 0\leq\lambda_{\rm fw}-\lambda_{\rm rev}\leq1.
    \end{align}
    
    The physical requirement we want to encode is that \emph{martensite must first be formed before it can transform back into austenite}\footnote{This reverse transformation is very specific, leading to the formation of plastically deformed austenite; see \cite{HEL-SED-19}.}; in other words, we require the forward and reverse transformations to occur consecutively, not simultaneously. This is exactly achieved by the scheme \eqref{eq:intro-ams-first}--\eqref{eq:intro-ams-second}. To see this take $q_1=\lambda_{\rm fw}$ and $q_2=\lambda_{\rm rev}$; then, the first minimization updates the forward transformation while the reverse variable is fixed, and the second updates the reverse transformation using the newly available martensite. 

\end{enumerate}

The main question is which \emph{continuous constitutive evolution} is selected by the AMS as $\tau\to0$.
In particular, whether the consecutive nature of the alternating dissipative processes persists truly in the limit.
Since the alternating update is an inherent part of the model, its limit may intentionally differ from the reference law associated with the JMS. Two mechanisms must be distinguished: a change in the effective dissipation and a change in the selection of constraint reactions.

\begin{enumerate}
    \item \textbf{Effective dissipation:}
        Due to the presence of the alternating dissipation potentials $R_A$
        and $R_B$, the algorithm may change the way
        the time-continuous solution dissipates energy.
        Under suitable assumptions (see \cite{MRS2025} for details) the limit solves
        the force balance inclusion \eqref{eq:intro-gradient-flow} with
        an effective dissipation potential
        \begin{align*}
            R_\mathrm{eff}(\dot{q}_1,\dot{q}_2)
            =
            R(\dot{q}_1,0) + R(0,\dot{q}_2),
        \end{align*}
        i.e., the dissipation in the directions
        $\dot{q}_1$ and $\dot{q}_2$ is decoupled;
        as it was in \eqref{eq:intro-ams-first}
        and \eqref{eq:intro-ams-second}.
        If the original dissipation potential already had the decoupled form
        \begin{align} \label{eq:intro-decoupled-dissipation}
            R(\dot{q}_1,\dot{q}_2) = r_1(\dot{q}_1) + r_2(\dot{q}_2),
        \end{align}
        we have $R_\mathrm{eff} = R$.

        \item \textbf{Constraint reaction}: When a constraint becomes active, it generates a reaction force, represented by a Lagrange multiplier in the evolution law. This reaction counteracts the driving force to prevent the state from leaving the admissible set. The way this reaction is selected, however, differs between joint and alternating minimization.

In the JMS, a single multiplier determines the reaction acting on both internal variables. At a smooth boundary point with outward unit normal \(\tena{n} = (n_1,n_2)\), the corresponding energy subgradient is
\[
\tena{\xi}
=
\mathrm D_{\tena q}e(\tenb\varepsilon(t),\tena q(t))
+\lambda\tena n,
\qquad \lambda\geq0.
\]

The reaction can balance the outward normal component of the driving force, while a tangential component can still produce coordinated motion along the boundary. In the AMS, each substep enforces the constraint separately and can therefore select its \emph{own multiplier}.

Physically, this means that the separate reactions can absorb a larger set of driving forces: a force that produces motion along the boundary under joint minimization may be completely balanced by the separate reactions under alternating minimization. 

This difference may persist as the time step tends to zero, even when the effective dissipation potential remains unchanged, \(R_{\mathrm{eff}}=R\). It is therefore part of the constitutive response selected by the alternating update. We want to understand which forces are absorbed by these constraint reactions and how their selection determines whether the state remains at rest or continues to evolve along the boundary.
\end{enumerate}

The effective-dissipation viewpoint is developed in \cite{MRS2025}. That work also discusses the failure of convergence to the joint evolution when subgradient compatibility is lost; see its Section~4.1 and Remark~7.6. We therefore focus here on the characterization and constitutive interpretation of the boundary selection in our constrained problem.

\section{Toy Problem}
\label{sec:toy-problem}

In this section, we illustrate how the shape of the energy landscape close to the admissible set boundary influences the evolution of the internal variables computed by
the joint (JMS) and alternating (AMS) minimization schemes.
Although we keep a very simple form of the energy and dissipation potentials and consider linear constraints, a moderate modification of the free energy landscape leads to very different results in terms of the two evolutions.

Motivated by the internal variables in \eqref{eq:vol-frac-NiTi}, we choose  
$
\tena{q}=(q_1,q_2)
$
where $q_1$, $q_2$ are \emph{scalar variables} that must lie in a strip $K$ of the phase plane defined by
\begin{align}
    K=\{(q_1,q_2)\in\mathcal{R}^2:0\leq q_1-q_2\leq1\}.
    \label{eq:toy-K}
\end{align}
We consider the following simplified energy function:
\begin{align}
    \label{eq:toy-energy}
    E(t,q_1,q_2)
    &= e(t, q_1, q_2) + I_K(q_1,q_2),
\end{align}
where $e$ is quadratic. Let us note that we have intentionally left aside the remaining variables, constraints, and other constitutive ingredients needed to describe any particular material to focus on the investigated essential features. In particular, in contrast to the general setting \eqref{eq:intro-gradient-flow}, the interaction between $\tena{q}$ and the remaining parameters is simplified to a mere time dependence.

Moreover, we consider a simple, decoupled dissipation potential
\begin{align}
    \label{eq:toy-dissipation}
    R(\dot q_1, \dot q_2)
    =
    \frac12\bigl(|\dot q_1|^2+|\dot q_2|^2\bigr)
    =
    R(\dot{q}_1, 0) + R(0,\dot{q}_2),
\end{align}
giving us $R_\mathrm{eff} = R$, cf. \eqref{eq:intro-decoupled-dissipation}.
The unidirectional constraint is not important so we omit it here for clarity.
In this setting, constructing the evolution of the internal variables via JMS \eqref{eq:intro-jms} means that in each time step $(q_1,q_2)$ move, within the admissible set, towards the minimum of the energy $e$, the effect of the dissipation lies only in limiting the velocity at which the state approaches the minima. 

Constructing the evolution of the internal variables via AMS \eqref{eq:intro-ams-first}--\eqref{eq:intro-ams-second} might seem similar, as also there, in each time step $(q_1,q_2)$, try to move towards lower energies. However, the \emph{key observation} is that, when using JMS, the direction of movement of $(q_1,q_2)$ is not restricted, the full energy landscape is seen and movement in any direction that lowers the energy is allowed. 

For the AMS, the situation is different, because it is \emph{only allowed to move in specific directions}, in our case only in directions parallel to the coordinate axes. In other words, the AMS only examines if \emph{the energy is lowered} along this one-dimensional cut - if it is it moves, otherwise it does not.

As the numerical examples below illustrate, for smooth energy landscapes -- as in the interior of the admissible set -- this plays only a minor role for the time evolution of the $(q_1,q_2)$ because the direction towards the minimum can be approximated by a suitable zig-zag line. However, once the boundary is hit, this can completely halt the evolution of the AMS-solution. 

\begin{figure}[!t]
    \centering
    \begin{subfigure}[t]{0.5\linewidth}
        \centering
        \includegraphics[width=\linewidth,trim=0 12pt 0 0,clip]{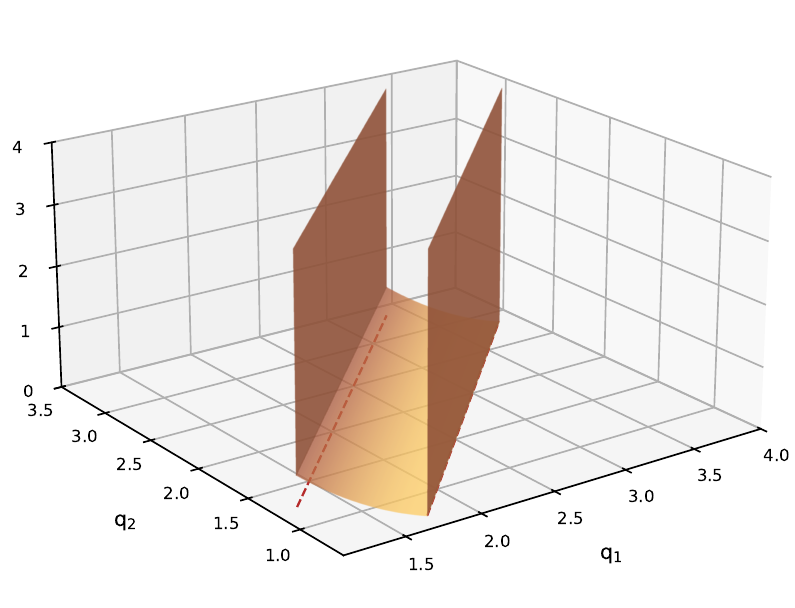}
        \caption{$\tfrac12(q_1-q_2-1)^2$.}
        \label{fig:num-E-a1}
    \end{subfigure}%
    \begin{subfigure}[t]{0.5\linewidth}
        \centering
        \includegraphics[width=\linewidth,trim=0 12pt 0 0,clip]{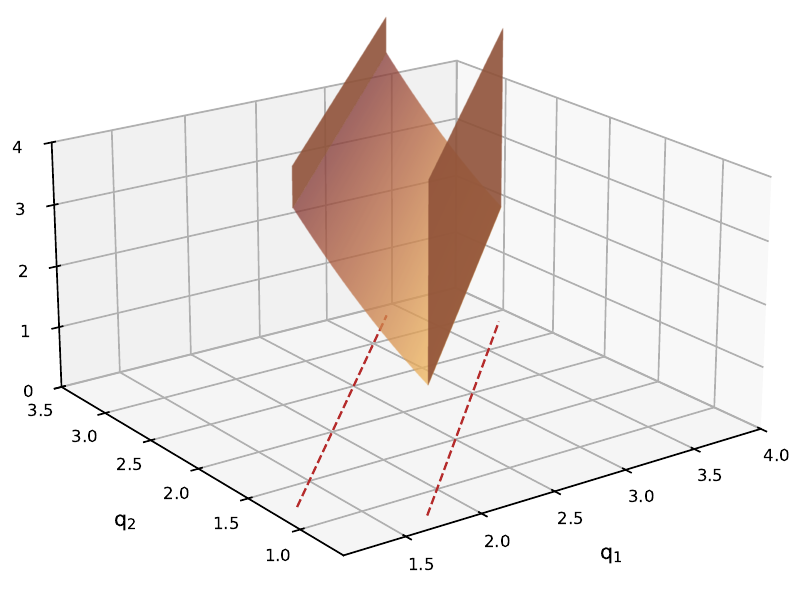}
        \caption{$\tfrac12(q_1-q_2-3)^2$.}
        \label{fig:num-E-a3}
    \end{subfigure}\par
    \begin{subfigure}[t]{0.5\linewidth}
        \centering
        \includegraphics[width=\linewidth,trim=0 7pt 0 10pt,clip]{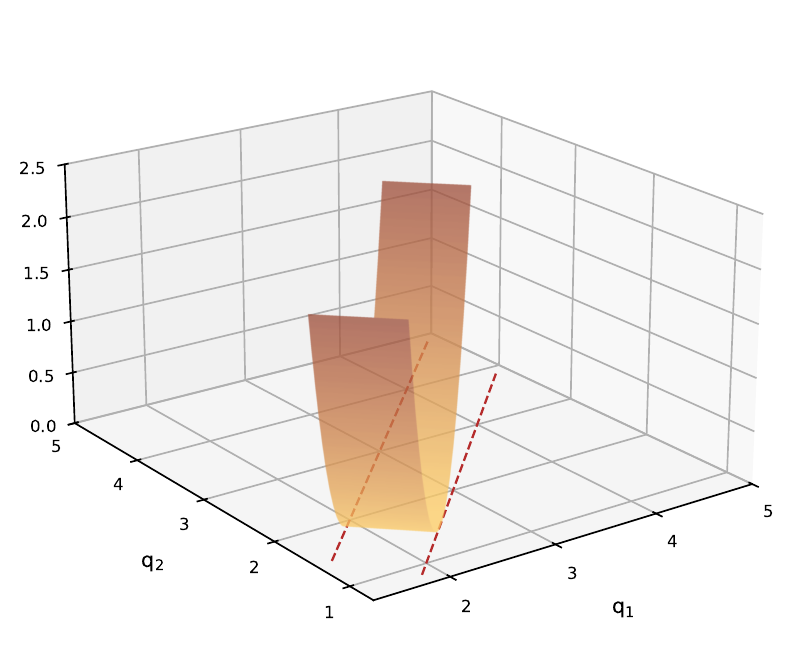}
        \caption{$\tfrac12(q_1+q_2-(t+3))^2$ at $t=1$.}
        \label{fig:num-E-b1}
    \end{subfigure}%
    \begin{subfigure}[t]{0.5\linewidth}
        \centering
        \includegraphics[width=\linewidth,trim=0 7pt 0 10pt,clip]{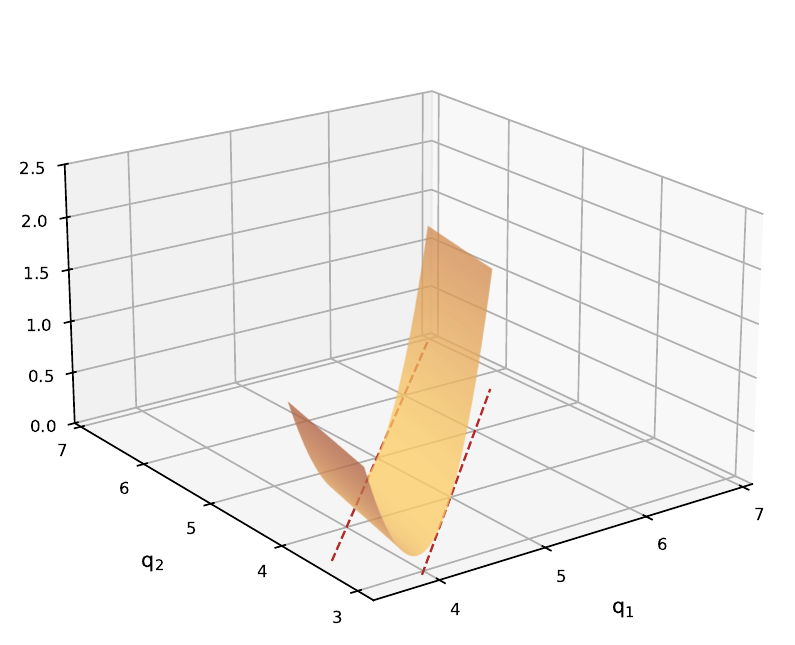}
        \caption{$\tfrac12(q_1-0.2q_2-(t+3))^2$ at $t=1$.}
        \label{fig:num-E-b-0.2}
    \end{subfigure}
    \caption{Quadratic terms of the smooth toy energies. The dashed red lines mark $\partial K$ in the plane $z=0$. In panels (a) and (b), the walls show a steep penalty used to visualize the ideal constraint. Panels (c) and (d) show the loading terms on $K$ at $t=1$.}
    \label{fig:num-E}
\end{figure}

We now provide three numerical simulations that illustrate the behavior. In all of them, we start the minimization processes from $\tena{q}^0 = (1,1)$, but we focus our attention on the evolution close to the boundary of the admissible set.
Fig.~\ref{fig:num-E} all variants of the two quadratic terms used to construct the three smooth energies.

\bigskip\bigskip

\paragraph{Case study 1 (Movement along the boundary): }
We first set
\begin{align*}
    e_I(t,q_1,q_2)
    =
    \frac{1}{2}(q_1 - q_2 - 1)^2
    +
    \frac{1}{2}(q_1 + q_2 - t-3)^2.
\end{align*}
The first term has its minimum on the boundary line $\{q_1 - q_2 = 1\} \subset \partial K$ and hence forces the solutions to move towards this line. The second term provides a time-dependent input and makes the solution move parallel to $\partial K$, following the moving target $q_1+q_2=t+3$. The evolutions of $(q_1,q_2)$ using JMS and AMS are compared in Fig. \ref{fig:num1ani}. It can be seen that the solutions obtained from both schemes follow a similar trajectory: they approach the line $\{q_1 - q_2 = 1\}$, and then they move along it. The JMS solution, as expected, moves along the (negative) gradient of $e$, which is indicated by the yellow arrow in the figure. The AMS solution, on the other hand, is allowed to move towards energy states on the cuts; its direction of movement is indicated by the black arrows. Therefore, once the solution hits the boundary, it cannot move further to the right, but it can still travel along the boundary by moving up into the domain and then right back to the boundary. To complement the snapshots, we provide the full evolution of $q_1$, $q_2$, their sum and the time derivative of the sum (the last two quantities indicate displacement along the strip and its discrete rate) for both schemes in Fig.~\ref{fig:num1plot}.

\rule{0pt}{3cm}

\noindent\begin{minipage}{\linewidth}
    \captionsetup{type=figure}
    \centering
    \includegraphics[width=\linewidth]{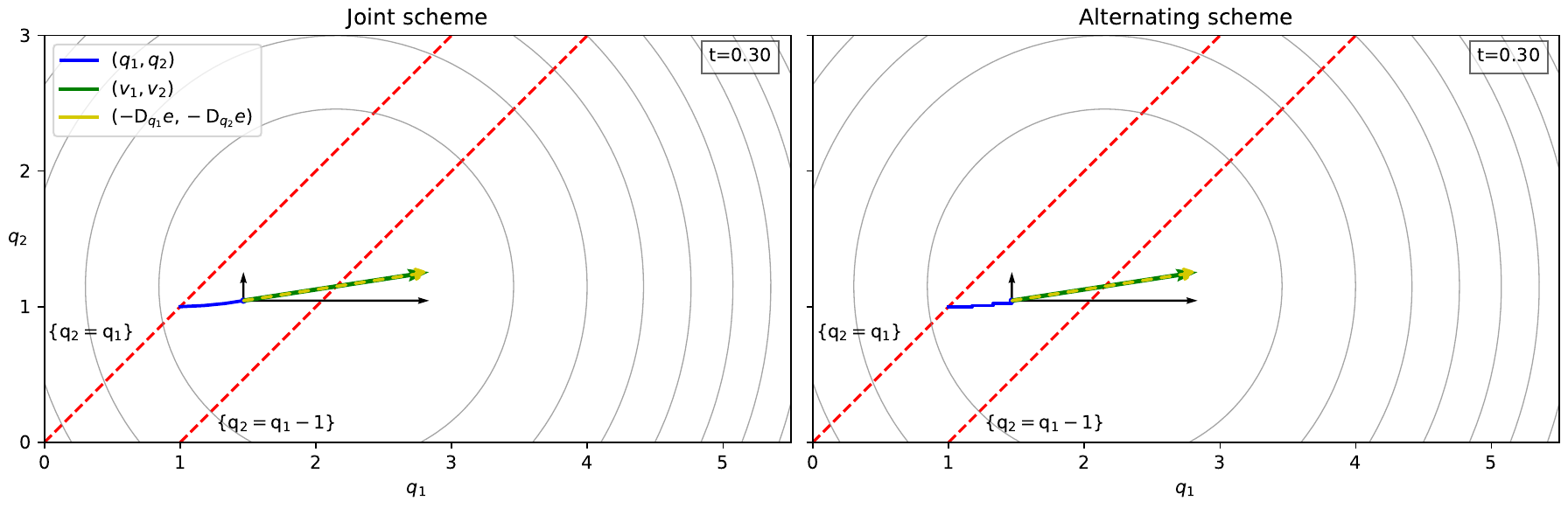}\par
    \includegraphics[width=\linewidth]{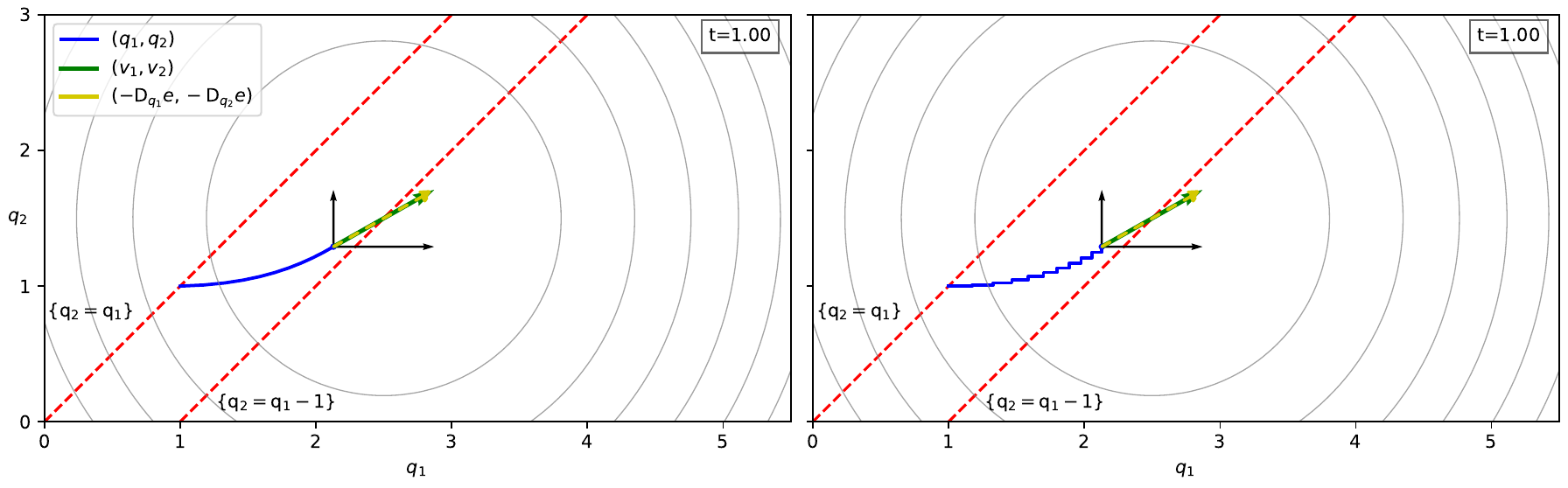}\par
    \includegraphics[width=\linewidth]{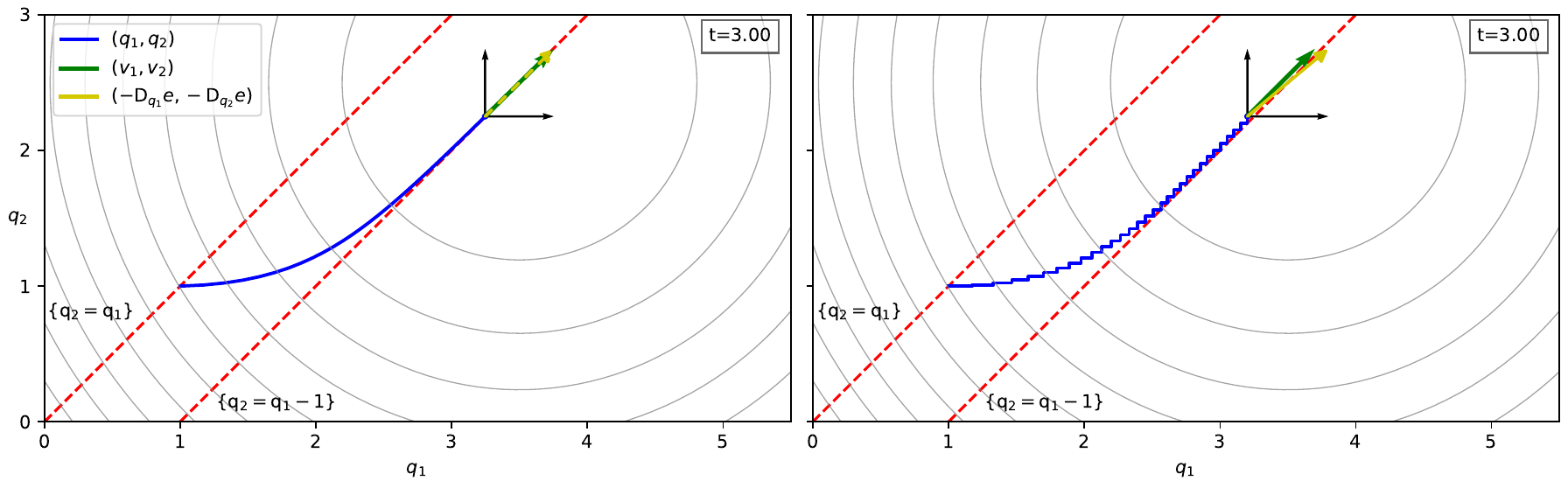}\par
    \caption
    {    Phase-plane snapshots of the JMS and AMS solutions with $\tau=0.1$ at $t=0.3, 1.0$ and $3.0$ driven by the energy in \textbf{Case study 1}:
        $e(t,q_1,q_2)=\tfrac12(q_1-q_2-1)^2+\tfrac12(q_1+q_2-(t+3))^2$.
        Isoenergetic curves are shown in gray and
        the boundary $\partial K$ is depicted by dashed red lines.
        The blue curves represent the trajectory, the green arrow indicates the
        discrete velocity, the yellow arrow is the negative gradient of $e$ and
        the black arrows are its components.
        }    
    \label{fig:num1ani}
    \par\vspace{2mm}
    \includegraphics[width=\linewidth]{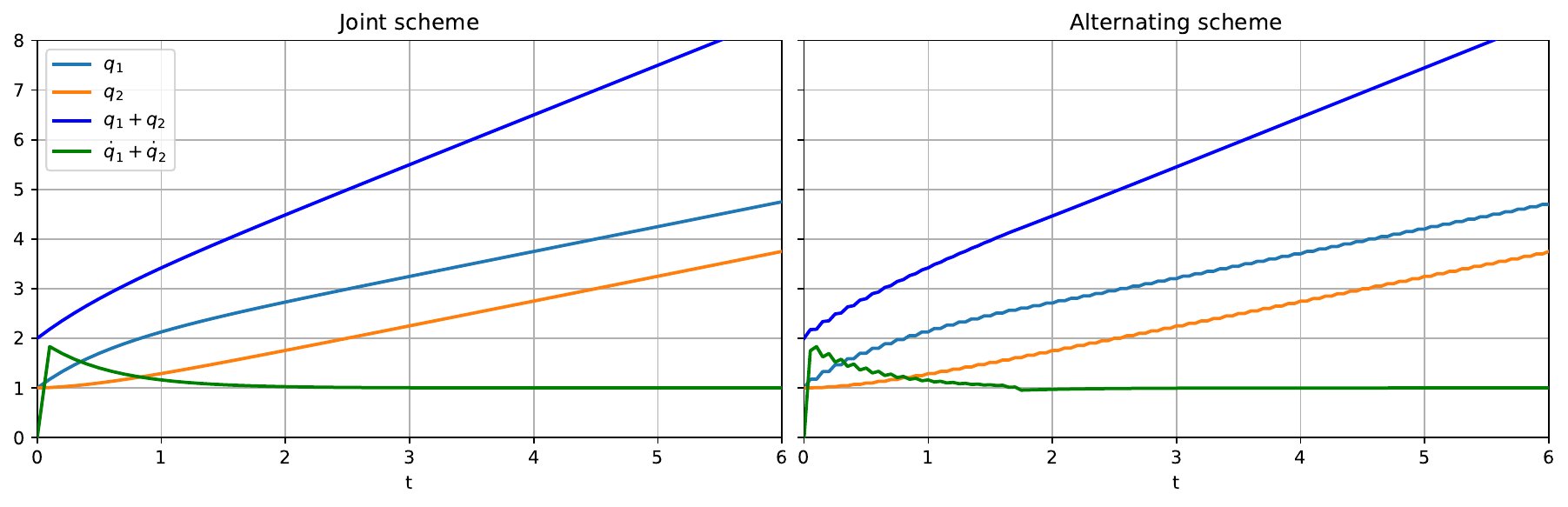}
    \caption{Discrete time evolution for $\tau=0.1$ of relevant scalars in \textbf{Case study 1} with
        $e(t,q_1,q_2)=\tfrac12(q_1-q_2-1)^2+\tfrac12(q_1+q_2-(t+3))^2$.
        The curves show
        $q_1$, $q_2$, their sum $q_1 + q_2$ corresponding to the position along $\partial K$
        and the tangential discrete velocity $\dot{q}_1+\dot{q}_2$.}
    \label{fig:num1plot}
\end{minipage}\par

\paragraph{Case study 2 (Halt of the AMS):} Next, we put
\begin{align*}
    e_{II}(t,q_1,q_2)
    =
    \frac{1}{2}(q_1 - q_2 - 1)^2
    +
    \frac{1}{2}(q_1 - 0.2q_2 - t-3)^2.
\end{align*}
The first term remains the same as in Case study 1 and forces the solutions to converge towards the boundary. However, the presence of the second changes the gradient-descent direction once the boundary has been reached (see yellow arrows) which leads to a qualitative difference of JMS and AMS solutions. 

\smallskip
The gradient descent direction points out of the domain, but movement tangential to the boundary \emph{still reduces energy} in each step, whence the JMS solution moves.
In contrast, along the $(1,0)$ direction ($q_1$-axis) \emph{alone} the energy could be lowered only by moving out of the domain, similarly for the $(0,1)$ direction ($q_2$-axis). Therefore, the AMS solution remains trapped in one point on the boundary for the remaining evolution. The corresponding scalar time histories are shown in Fig.~\ref{fig:num2plot}.

\bigskip
\begin{figure}[h!]
    \centering
    \includegraphics[width=\linewidth]{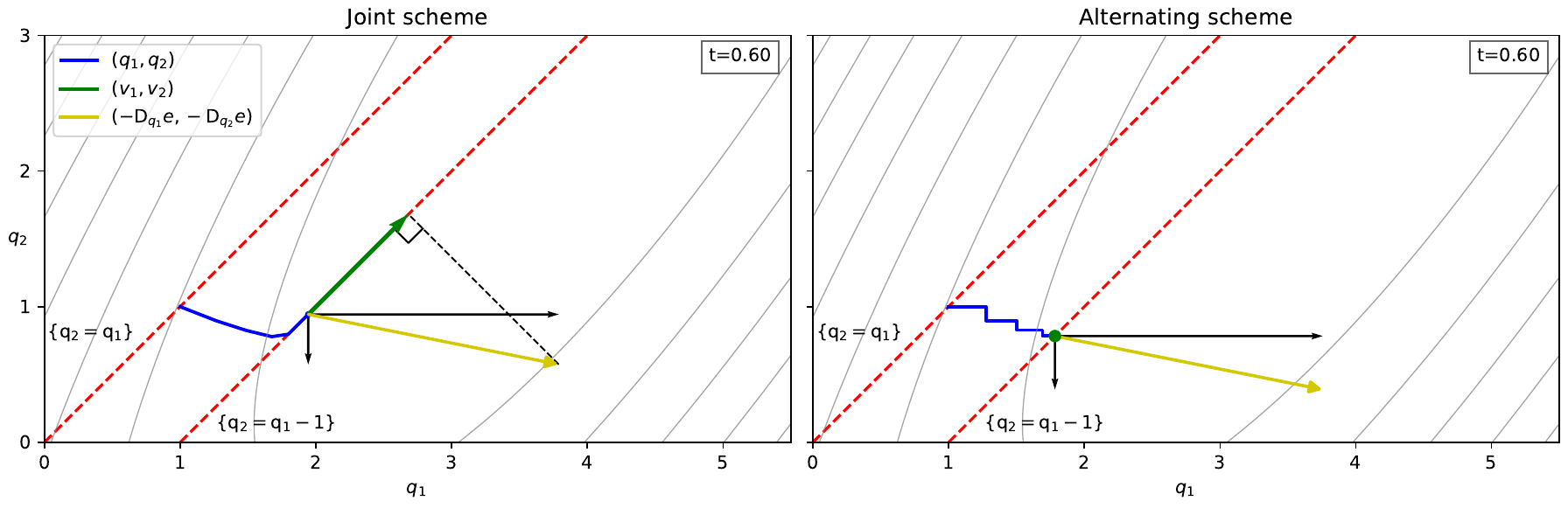}\par
    \vspace{4mm}
    \includegraphics[width=\linewidth]{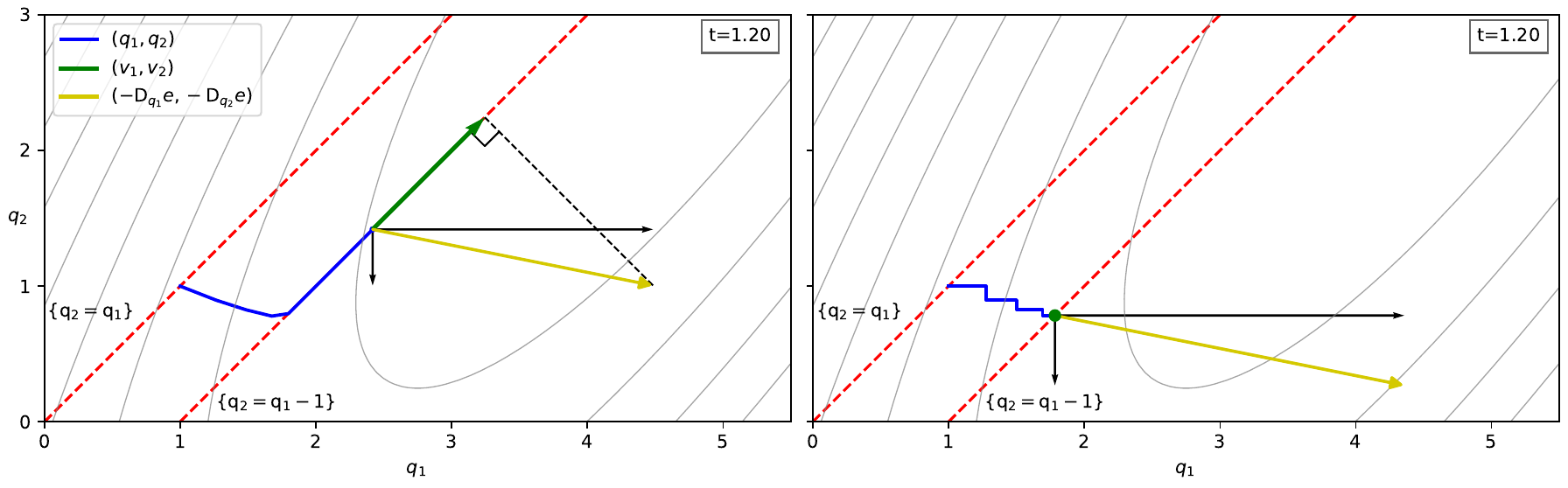}\par
    \vspace{4mm}
    \includegraphics[width=\linewidth]{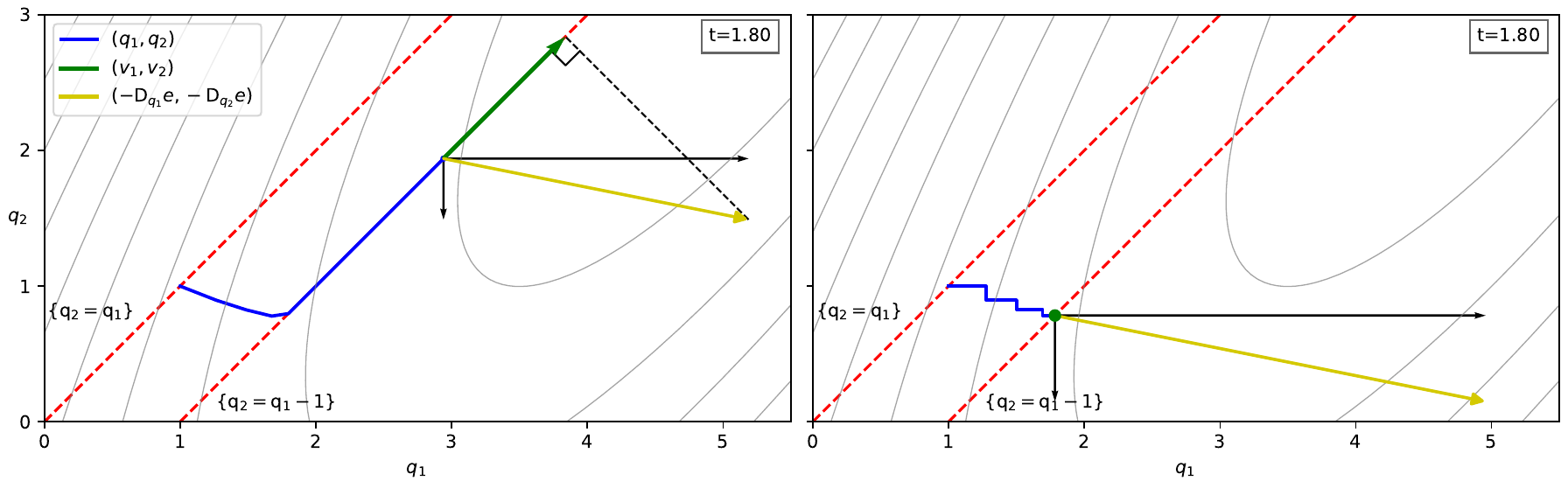}\par
    \caption{Phase-plane snapshots for $\tau=0.1$ at $t=0.6, 1.2, 1.8$ for \textbf{Case study 2} with
        $e(t,q_1,q_2)=\tfrac12(q_1-q_2-1)^2+\tfrac12(q_1-0.2q_2-(t+3))^2$.
        Colors and arrows are as in Fig.~\ref{fig:num1ani}.}
    \label{fig:num2ani}
\end{figure}

\newpage
\noindent\begin{minipage}{\linewidth}
    \captionsetup{type=figure}
    \centering
    \includegraphics[width=\linewidth]{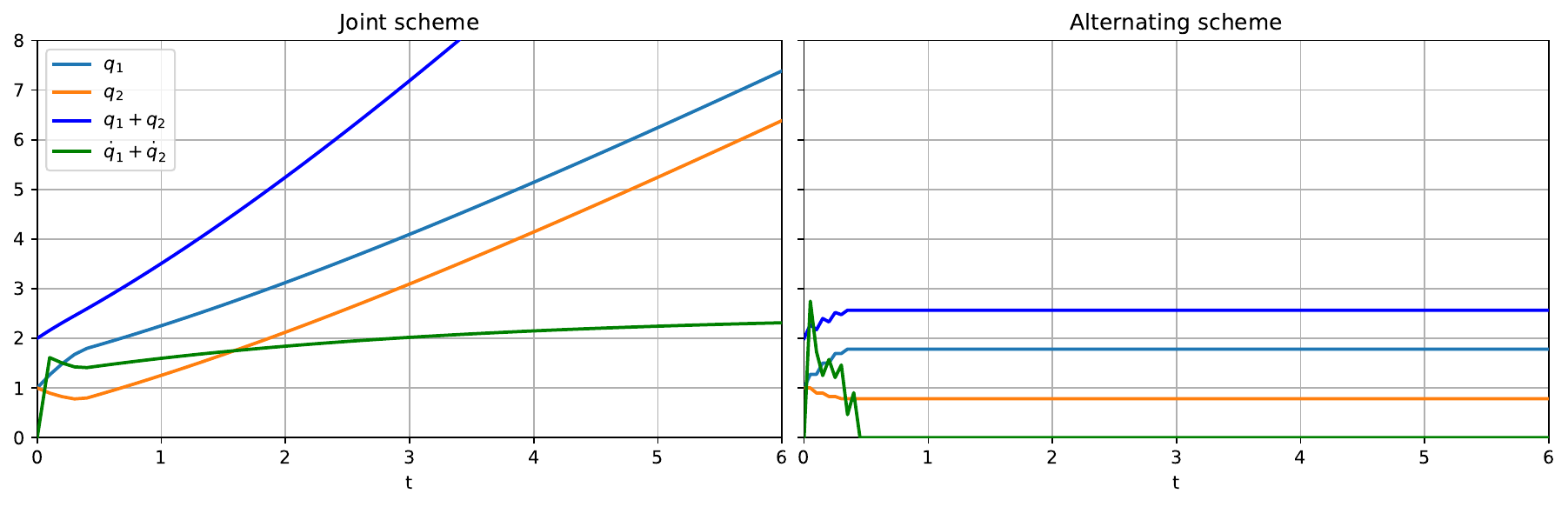}
    \caption{Discrete time evolution for $\tau=0.1$ of relevant scalars in \textbf{Case study 2} with
        $e(t,q_1,q_2)=\tfrac12(q_1-q_2-1)^2+\tfrac12(q_1-0.2q_2-(t+3))^2$.
        The curves show
        $q_1$, $q_2$, their sum $q_1 + q_2$ corresponding to the position along $\partial K$
        and the tangential discrete velocity $\dot{q}_1+\dot{q}_2$.}
    \label{fig:num2plot}
\end{minipage}\par

\paragraph{Case study 3 (Delayed movement of the AMS):} Finally, we take
\begin{align*}
    e_{III}(t,q_1,q_2)
    =
    \frac{1}{2}(q_1 - q_2 - 3)^2
    +
    \frac{1}{2}(q_1 + q_2 - t-3)^2.
\end{align*}
The time-dependent term is the same as in the first example; however, the first term shifts the minimum further away from the boundary into the non-admissible region; compare the isoenergetic curves (marked in gray) in Fig. \ref{fig:num3ani} with those in Fig. \ref{fig:num1ani}. 

Whereas JMS works similarly to the second example and the solution moves along the boundary to get as close as possible to the current minimum, the AMS solution combines the features observed in both previous examples. Indeed, initially, the solution is dragged onto the boundary, where it stops, since both movements that reduce the energy in the first or second half-steps would lead to leaving the admissible strip. However, as time increases and the energy landscape around the solution changes due to the time-dependent energy term, it becomes possible to lower the energy by moving in $q_2$ into the strip whence movement becomes possible, as in the first example.

\noindent\begin{minipage}{\linewidth}
    \captionsetup{type=figure}
    \centering
    \includegraphics[width=\linewidth]{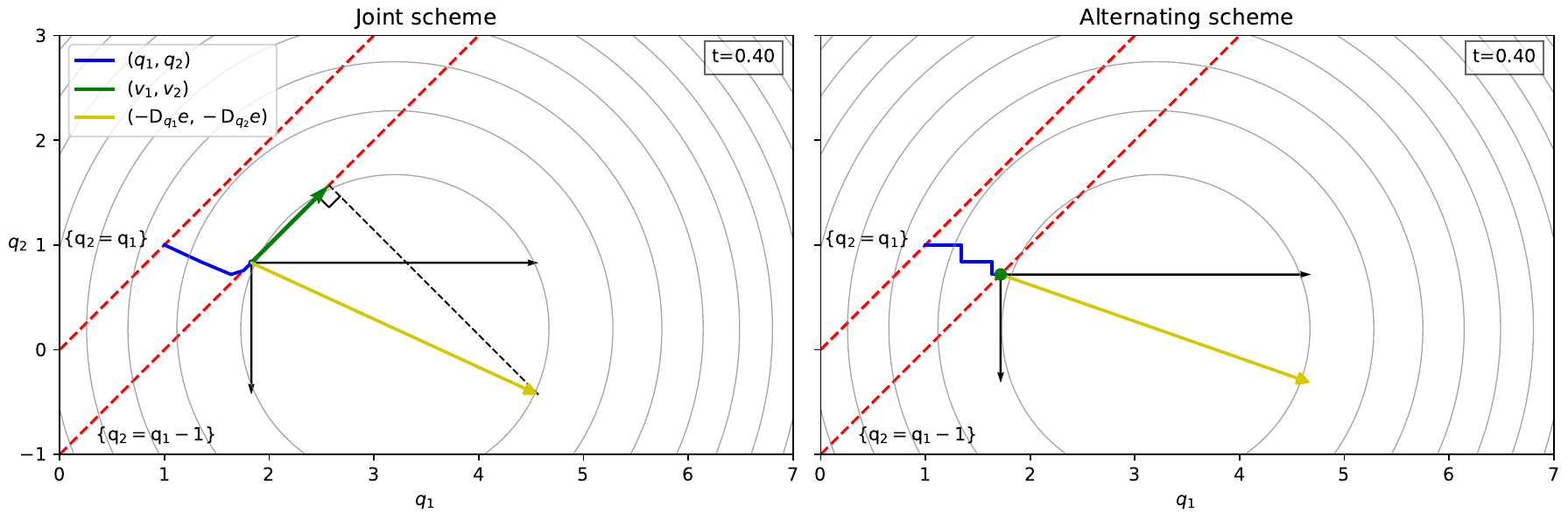}\par
    \vspace{4mm}
    \includegraphics[width=\linewidth]{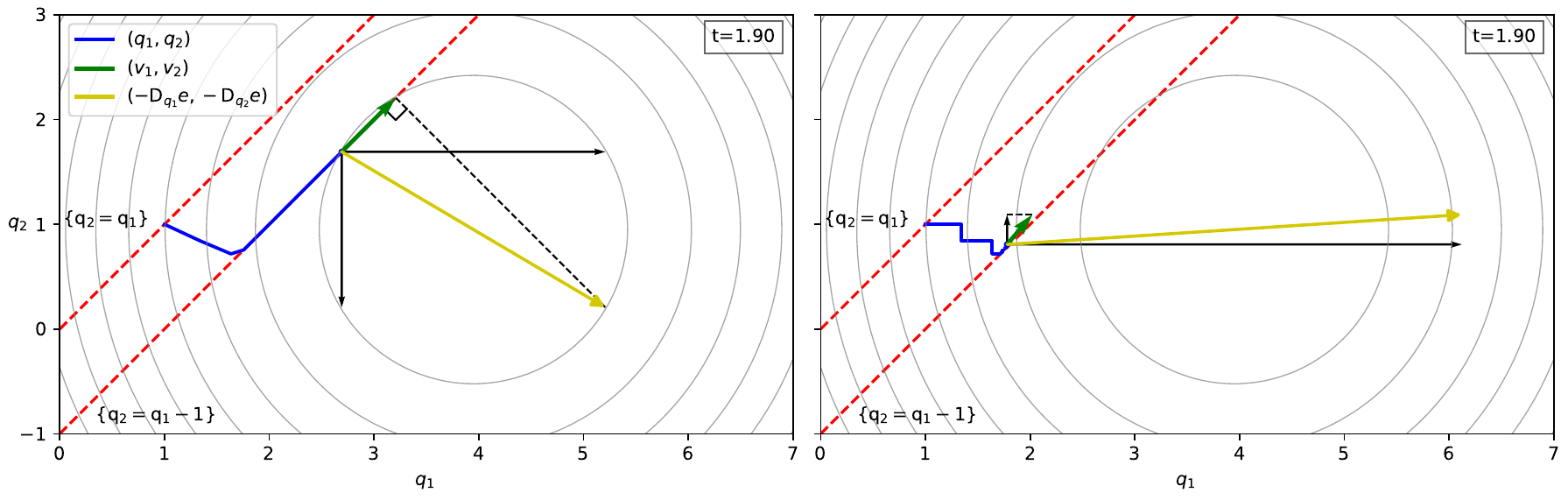}\par
    \caption{Phase-plane snapshots for $\tau=0.1$ at $t=0.4, 1.9$ and $t=3$ (on the next page) for \textbf{Case study 3} with
        $e(t,q_1,q_2)=\tfrac12(q_1-q_2-3)^2+\tfrac12(q_1+q_2-(t+3))^2$.
        Colors and arrows are as in Fig.~\ref{fig:num1ani}.}
    \label{fig:num3ani}
\end{minipage}\par

\newpage
\noindent\begin{minipage}{\linewidth}
    \captionsetup{type=figure}
    \ContinuedFloat
    \centering
    \includegraphics[width=\linewidth]{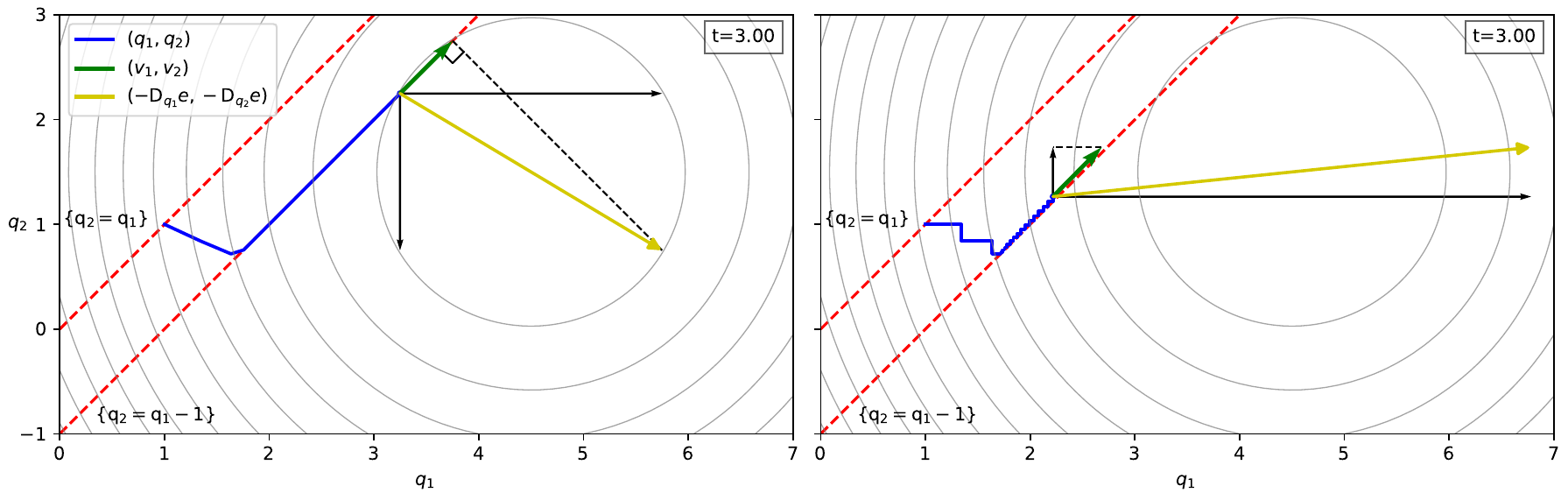}\par
    \caption[]{\textbf{Case study 3} (continued). Phase-plane snapshot at $t=3$.}
\end{minipage}\par
\medskip
\noindent\begin{minipage}{\linewidth}
    \captionsetup{type=figure}
    \centering
    \includegraphics[width=\linewidth]{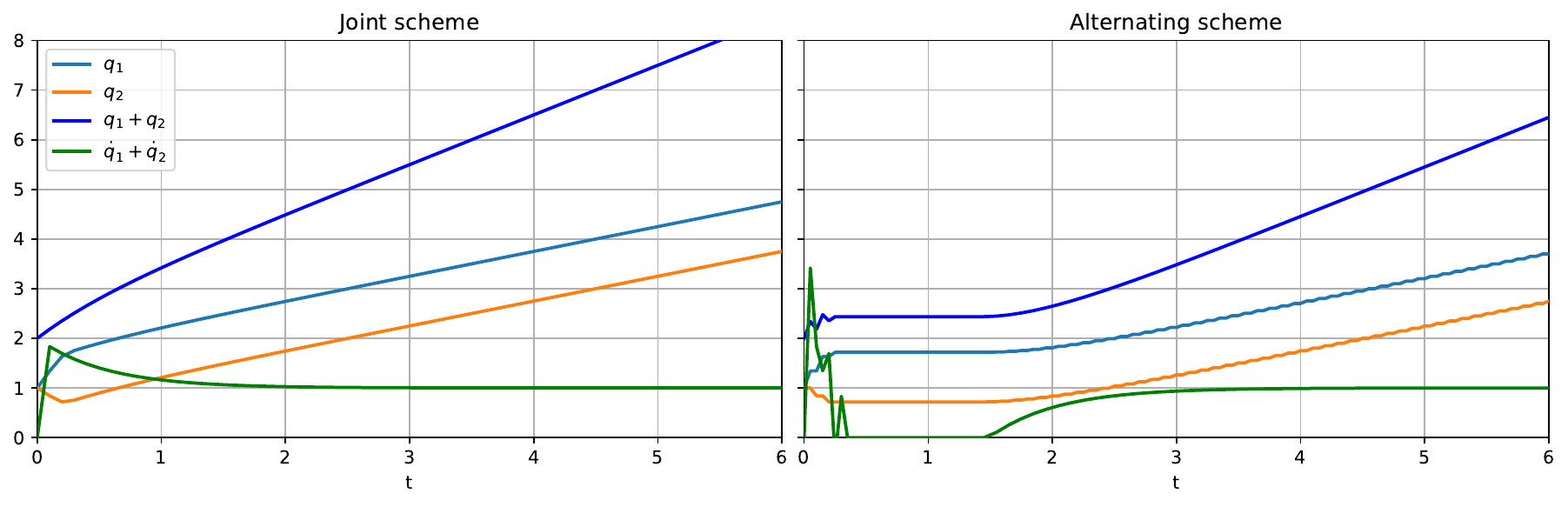}
    \caption{Discrete time evolution for $\tau=0.1$ of relevant scalars in \textbf{Case study 3} with
        $e(t,q_1,q_2)=\tfrac12(q_1-q_2-3)^2+\tfrac12(q_1+q_2-(t+3))^2$.
        The curves show
        $q_1$, $q_2$, their sum $q_1 + q_2$ corresponding to the position along $\partial K$
        and the tangential discrete velocity $\dot{q}_1+\dot{q}_2$.}
    \label{fig:num3plot}
\end{minipage}\par

\subsection{Mathematical Formalization}

It is our goal to represent the behavior observed in the three case studies through closed-form equations. To this end, we need to move from the minimization schemes to the \emph{Euler--Lagrange equations} or \emph{first-order optimality conditions} that they induce. Because we perform minimization in the presence of a constraint, we are forced to introduce \emph{Lagrange multipliers} that determine how much of the smooth driving force $\mathrm D_{(q_1,q_2)}e$ is compensated by the constraint and which part remains available to drive the evolution. Since the dissipation is the same for both schemes, it is exactly this \emph{different compensation by the constraint} that constitutes the difference between the evolution driven by the AMS and the JMS. 

Let us start by putting down the first-order optimality conditions for the JMS \eqref{eq:intro-jms} that read
\begin{align}
    0=\frac{q^{n}_{\tau,1} - q^{n-1}_{\tau,1}}{\tau}
    +\mathrm{D}_{q_1} e(t_n,q^{n}_{\tau,1},q^{n}_{\tau,2})+
    \lambda^n_\tau n_1, \qquad 
    0=
    \frac{q^{n}_{\tau,2} - q^{n-1}_{\tau,2}}{\tau}
    +
    \mathrm{D}_{q_2} e(t_n,q^{n}_{\tau,1},q^{n}_{\tau,2})
    +
    \lambda^n_\tau n_2.
    \label{toy-EL}
\end{align}
Here, $\lambda$ is the Lagrange multiplier that is $0$ as long as the solutions are inside $K$ and may become positive if the solutions hit the boundary. Moreover, $\tena{n}=(n_1,n_2)$ is the unit outward normal of the boundary; notice that this normal differs depending on which boundary part the solution hits.

Now if two successive states lie on the same boundary component, we have that  
\[
\frac{q^n_{\tau,1}-q^{n-1}_{\tau,1}}{\tau}n_1
+\frac{q^n_{\tau,2}-q^{n-1}_{\tau,2}}{\tau}n_2=0.
\]
Multiplying the two equations in \eqref{toy-EL} by $n_1$ and $n_2$, respectively, and adding them gives
\begin{align*}
    \lambda^n_\tau =
    -
    \mathrm{D}_{q_1} e(t_n, q^n_{\tau,1}, q^n_{\tau,2})
    n_1
    -
    \mathrm{D}_{q_2} e(t_n, q^n_{\tau,1}, q^n_{\tau,2})
    n_2,
\end{align*}
 which gives the conclusion observed in the case studies: due to the constraint (represented by the multiplier), the outward normal component of the smooth driving force is compensated, but the tangential component can still produce motion. The same calculation can be transferred to the limiting, time-continuous, equations.

For the AMS \eqref{eq:intro-ams-first}--\eqref{eq:intro-ams-second}, the two first-order optimality conditions read
\begin{align}
    0=
    \frac{q^{n}_{\tau,1} - q^{n-1}_{\tau,1}}{\tau}+
    \mathrm{D}_{q_1} e(t_n,q^{n}_{\tau,1},q^{n-1}_{\tau,2}) + \lambda^{n-1/2}_\tau n_1, \qquad
    0=
    \frac{q^{n}_{\tau,2} - q^{n-1}_{\tau,2}}{\tau}
    +
    \mathrm{D}_{q_2} e(t_n,q^{n}_{\tau,1},q^{n}_{\tau,2})
    +
    \lambda^n_\tau n_2,
    \label{toy-AMS-EL}
\end{align}
the \emph{key difference} to the JMS-setting is that now we have two distinct Lagrange multipliers in the two equations in \eqref{toy-AMS-EL}. Consider a state on the boundary for which
\[
-\mathrm D_{q_1}e \cdot n_1 \geq0,
\qquad
-\mathrm D_{q_2}e \cdot n_2\geq0,
\]
meaning that along both allowed cuts energy could only be lowered by leaving the domain which is not possible and therefore it holds that 
$$
\frac{q^n_{\tau,1}-q^{n-1}_{\tau,1}}{\tau} = 0, \qquad \frac{q^n_{\tau,2}-q^{n-1}_{\tau,2}}{\tau} = 0.
$$
In other words, the smooth driving forces have to be completely compensated by the multipliers and so
\begin{align*}
    \lambda^{n-1/2}_\tau=
    \frac{-\mathrm{D}_{q_1}e(t_n,q^n_{\tau,1}, q^{n-1}_{\tau,2})}{n_1},
    \qquad
    \lambda^{n}_\tau
    =
    \frac{-\mathrm{D}_{q_2}e(t_n,q^n_{\tau,1}, q^{n}_{\tau,2})}{n_2}.
\end{align*}

In Case study 1 and in the later evolution of Case study 3, we have a different situation because
\[
-\mathrm D_{q_1}e \cdot n_1\geq0,
\qquad
-\mathrm D_{q_2}e \cdot n_2 < 0,
\]
meaning that along the $q_1$-cut energy could only be lowered by leaving the domain (which is not possible),
but along the $q_2$-cut energy is actually lowered by entering the domain.
However, once the solution moved a little bit inside the domain, this created room to also increase $q_1$ and return to the right boundary.
We will show in Theorem 4.2 ahead that the second component follows its own smooth driving force,
while the first component is such that the solution stays on the boundary.
Thus, the two multipliers are no longer determined by separate arrest conditions: one vanishes, and the other is selected by the motion of the inward-moving process.

\begin{figure}[h]
    \centering
    \includegraphics[width=\linewidth]{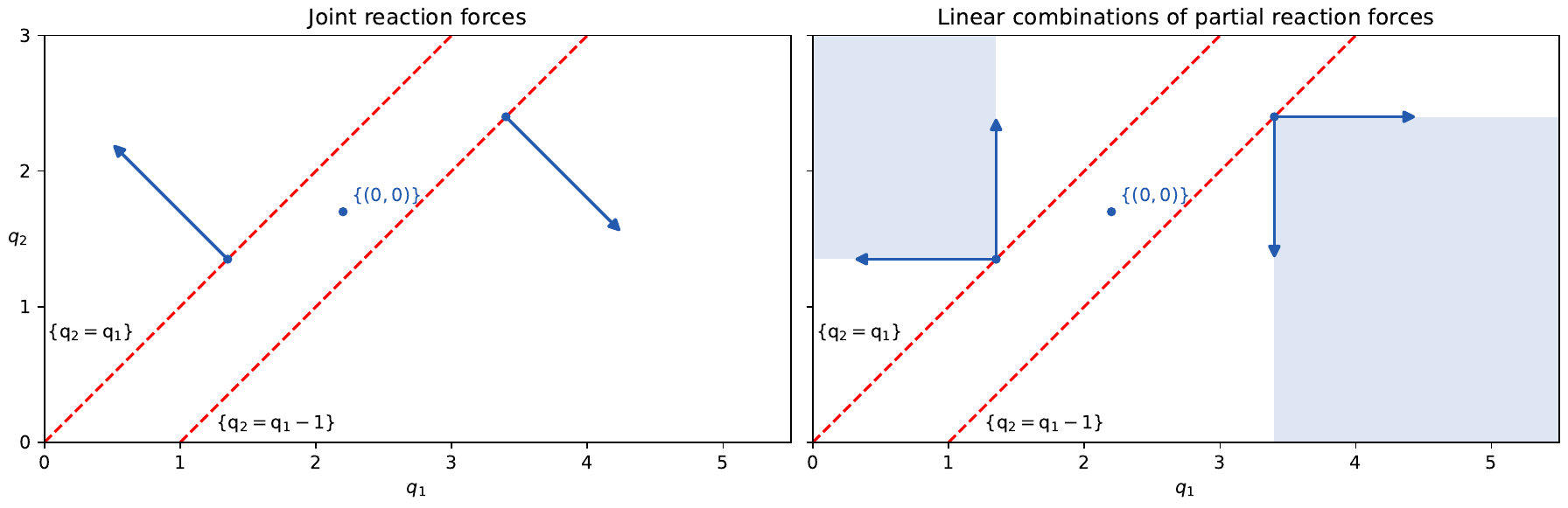}
    \caption{Boundary of the domain $K = \{(q_1,q_2) \in \mathcal{R}^2:\, 0\leq q_1-q_2 \leq 1\}$ marked with a dashed red line. Joint reaction forces of the corresponding constraint are shown on the left: they form outward rays orthogonal to $\partial K$. The partial reaction forces are on the right: each forms an outward ray
        aligned with one of the coordinate axes,
        and their linear combination is therefore
        a whole quadrant. At any interior point of $K$, both reaction forces vanish.}
    \label{fig:toy-cross-product}
\end{figure}

\vspace{1ex}
\textbf{Remark (normal cone):} Finally, let us compare the characterization above with the subdifferential of the total energy including the non-smooth indicator function (see Appendix \ref{app:convex} for a definition). The joint and partial subdifferentials satisfy
\begin{align*}
    \partial_{(q_1,q_2)} E(t,q_1,q_2)
    &=
    \mathrm{D}_{(q_1,q_2)}e(t,q_1,q_2)
    +
    N_K(q_1,q_2) \\
    (\partial_{q_1} E
    \times
    \partial_{q_2} E)
    (t,q_1,q_2)
    &=
    \mathrm{D}_{(q_1,q_2)}e(t,q_1,q_2)
    +
    N_{[q_2, q_2 + 1]}(q_1)
    \times
    N_{[q_1-1, q_1]}(q_2).
\end{align*}
At either boundary component, the joint normal cone is an outward ray, whereas the product of the partial normal cones is a quadrant; see also Fig.~\ref{fig:toy-cross-product}. Consequently any element of the subdifferentials above has the form
\begin{align*}
\tena{\xi}
&=\mathrm D_{(q_1,q_2)}e+\lambda(n_1,n_2),\\
\tena{\xi}_{\mathrm{eff}}
&=\mathrm D_{(q_1,q_2)}e+(\lambda_A n_1,\lambda_B n_2).
\end{align*}
Knowing the ray and the smooth energy alone already characterizes the JMS evolutions completely. However, knowing the quadrant alone does not determine the AMS evolution: it contains all the possible reactions, but does not specify which pair of multipliers the alternating scheme selects. Characterizing that selection in terms of the smooth energy is the purpose of the analysis below.

\textbf{Remark (code implementation):}
To compute the numerical solution, we wrote a Python script
using the \emph{scipy.optimize} library.
For both schemes the Powell minimization method was used.
For the JMS we replaced the indicator function by a steep
quadratic penalty outside the domain $K$.
See the available script for more details.

\section{Main Theorems}
\label{sec:theorems}

The numerical experiments suggest that the alternating minimization scheme selects its own constraint reactions and can therefore produce a constitutive response different from joint minimization. We now state the corresponding continuous evolution laws. The central result describes how the separate reactions are selected at an active constraint. 

We rephrase the toy problem into a slightly more general setup.
To this end, we consider $\tena{q}=(\tena{q}_1,\tena{q}_2)\in\mathcal{R}^{m_1}\times\mathcal{R}^{m_2}$, where $m_1+m_2=m$, and the admissible set
\[
    K
    =
    \{\tena{q}\in\mathcal{R}^m:c_1\leq\tena{a}\cdot\tena{q}\leq c_2\},
    \quad
    \text{with } c_1<c_2,
    \quad
    \text{and }
    \tena{a} = (\tena{a}_1, \tena{a}_2)
    \in
    \mathcal{R}^{m_1}\times\mathcal{R}^{m_2}
    \text{ a fixed unit vector s.t. }
    \tena{a}_1 \neq 0 \neq \tena{a}_2,
\]
so that the boundary of $K$ consists of two flat components;
this allows us to concentrate on the constraint reactions without additional geometric complications.
On either component of $\partial K$,
$\tena{n}=(\tena{n}_1,\tena{n}_2)$ denotes its outward unit normal,
and $\tena{n}=\tena{a}$ on $\{\tena{a}\cdot\tena{q}=c_2\}$ and $\tena{n}=-\tena{a}$ on $\{\tena{a}\cdot\tena{q}=c_1\}$.
Nevertheless, we believe our results could be extended to sufficiently smooth domains,
with a suitably tamed dependence of the normal vector $\tena{n}$ on the state $\tena{q}$.

The stored energy and dissipation potential are given as
\begin{align*}
E(t,\tena{q})&=e(t,\tena{q})+I_K(\tena{q}),&
e(t,\tena{q})&=\tfrac12\tenb{A}(\tena{q}-\tena{q}_{\mathrm D}(t))\cdot(\tena{q}-\tena{q}_{\mathrm D}(t)),\\
R(\dot{\tena{q}})&=\tfrac12\tenb{B}\dot{\tena{q}}\cdot\dot{\tena{q}}.
\end{align*}
The vector $\tena{q}_{\mathrm D}\in \mathrm{W}^{1,\infty}(0,T;\mathcal{R}^m)$ is prescribed and encodes the dependence on the small strain tensor $\tenb{\varepsilon}(t)$.
The matrices $\tenb{A},\tenb{B}\in\mathcal{R}^{m\times m}$ are constant, symmetric, and positive definite with a block structure
\begin{align*}
    \tenb{A}
    =
    \begin{bmatrix}
        \tenb{A}_{11} & \tenb{A}_{12} \\
        \tenb{A}_{12}^\top & \tenb{A}_{22}
    \end{bmatrix},
    \qquad
    \tenb{B}
    =
    \begin{bmatrix}
        \tenb{B}_{11} & \tenb{B}_{12} \\
        \tenb{B}_{12}^\top & \tenb{B}_{22}
    \end{bmatrix},
\end{align*}
induced by the split $\mathcal{R}^m = \mathcal{R}^{m_1} \times \mathcal{R}^{m_2}$.
Thus the alternating dissipation potentials and their derivatives are given by
\begin{align*}
    R_A(\dot{\tena{q}})
    &=
    R(\dot{\tena{q}}_1,0)
    +
    I_{\left\{ \tena{0} \right\}} (\dot{\tena{q}}_2)
    =
    \frac{1}{2}
    \tenb{B}_{11} \dot{\tena{q}}_1 \cdot \dot{\tena{q}}_1
    +
    I_{\left\{ \tena{0} \right\}} (\dot{\tena{q}}_2),
    &
    \mathrm{D}_{\dot{\tena{q}}_1} R_A(\dot{\tena{q}})
    &=
    \tenb{B}_{11} \dot{\tena{q}}_1
    \\
    R_B(\dot{\tena{q}})
    &=
    I_{\left\{ \tena{0} \right\}} (\dot{\tena{q}}_1)
    +
    R(0, \dot{\tena{q}}_2)
    =
    I_{\left\{ \tena{0} \right\}} (\dot{\tena{q}}_1)
    +
    \frac{1}{2}
    \tenb{B}_{22} \dot{\tena{q}}_2 \cdot \dot{\tena{q}}_2,
    &
    \mathrm{D}_{\dot{\tena{q}}_2} R_B(\dot{\tena{q}})
    &=
    \tenb{B}_{22} \dot{\tena{q}}_2
\end{align*}

The dual dissipation potentials $R^*$, see Appendix~\ref{app:convex}, and their derivatives are
\begin{align}
\label{eq:main-R_A-dual}
    R_A^*(\tena{\xi})
    &=
    \tfrac12 (\tenb{B}_{11})^{-1}\tena{\xi}_1\cdot\tena{\xi}_1,&
    \mathrm D_{\tena{\xi}}R_A^*(\tena{\xi})&=( (\tenb{B}_{11})^{-1}\tena{\xi}_1,\tena{0}),\\
    R_B^*(\tena{\xi})
    &=
    \tfrac12 (\tenb{B}_{22})^{-1} \tena{\xi}_2\cdot\tena{\xi}_2,&
    \mathrm D_{\tena{\xi}}
    R_B^*(\tena{\xi})&=(\tena{0},(\tenb{B}_{22})^{-1}\tena{\xi}_2),
    \label{eq:main-R_B-dual}
\end{align}
where $\tena{\xi}=(\tena{\xi}_1,\tena{\xi}_2) \in \mathcal{R}^{m_1} \times \mathcal{R}^{m_2}$.
The effective potentials satisfy
\[
    R_{\mathrm{eff}}^*=R_A^*+R_B^*,
    \qquad
    R_{\mathrm{eff}}(\dot{\tena{q}})
    =
    R(\dot{\tena{q}}_1,0)
    +
    R(0, \dot{\tena{q}}_2)
    =
    \tfrac12\tenb{B}_{11}\dot{\tena{q}}_1\cdot\dot{\tena{q}}_1
    +
    \tfrac12\tenb{B}_{22}\dot{\tena{q}}_2\cdot\dot{\tena{q}}_2.
\]
Thus $R_{\mathrm{eff}}=R$ when $\tenb{B}_{12}=0$. 

Finally, let us introduce the interpolants needed in the theorem statements.
We denote by $\hat{\tena{q}}_\tau : [0,T] \to \mathcal{R}^m$ the continuous, piecewise affine
interpolant of the full-step states
$\tena{q}^n_\tau=(\tena{q}_{\tau,1}^n, \tena{q}_{\tau,2}^n)$.
For $t \in (t_{n-1},t_n]$, we set
\begin{align*}
    \underline{\tena{q}}_\tau
    (t)
    =
    \tena{q}^{n-1}_\tau,
    \qquad
    \tilde{\tena{q}}_\tau(t)
    =
    (\tena{q}_{\tau, 1}^n,\tena{q}_{\tau,2}^{n-1}),
    \qquad
    \bar{\tena{q}}_\tau(t)
    =
    \tena{q}^n_\tau,
\end{align*}
and at $t=0$ we assign the given initial value
$\tena{q}^0\in K \subset \mathcal{R}^m$.
The convergence $\tau \to 0$ means there is a sequence of time steps
$\tau_k \to 0$, but we drop the index $k$ for the sake of brevity.

\textbf{Theorem 4.1 (Unconstrained AMS) - due to \cite{MRS2025}.} Retain the quadratic energy and prescribed loading above, but set $E=e$
thereby suppressing the constraint; that is, both minimizations \eqref{eq:intro-ams-coord1}--\eqref{eq:intro-ams-coord2} are performed over the entire spaces.
Each subproblem has a unique minimizer. As $\tau\to0$, the interpolants satisfy
\begin{align*}
\hat{\tena{q}}_\tau&\rightharpoonup\tena{q}&&\text{in }\mathrm{W}^{1,2}(0,T;\mathcal{R}^m),\\
\hat{\tena{q}}_\tau,\ \underline{\tena{q}}_\tau,\ \tilde{\tena{q}}_\tau,\ \bar{\tena{q}}_\tau&\longrightarrow\tena{q}&&\text{uniformly on }[0,T],
\end{align*}
where $\tena{q}: [0,T] \to \mathcal{R}^m$ is the unique solution of
\[
0=\mathrm D_{\dot{\tena{q}}}R_{\mathrm{eff}}(\dot{\tena{q}}(t))+\mathrm D_{\tena{q}}e(t,\tena{q}(t)),\qquad \tena{q}(0)=\tena{q}^0.
\]
In particular, when $\tenb{B}_{12}=0$, the unconstrained AMS and JMS have the same continuous limit. The result holds for the whole family of time steps because the limiting equation has a unique solution. 

Theorem 4.1 is a special case of the setting considered in \cite{MRS2025} and therefore we omit its proof here.

\textbf{Theorem 4.2 (Constrained AMS and selection of the driving forces).} Assume the  setting stated above. Then, both AMS subproblems have unique minimizers. Moreover, for every sequence $\tau\to0$, there exist a (not relabeled) subsequence and $\tena{q}\in \mathrm{W}^{1,2}(0,T;\mathcal{R}^m)$ such that
\begin{align*}
\hat{\tena{q}}_{\tau}&\rightharpoonup\tena{q}&&\text{in }\mathrm{W}^{1,2}(0,T;\mathcal{R}^m),\\
\hat{\tena{q}}_{\tau},\ \underline{\tena{q}}_{\tau},\ \tilde{\tena{q}}_{\tau},\ \bar{\tena{q}}_{\tau}&\longrightarrow\tena{q}&&\text{uniformly on }[0,T].
\end{align*}
The limit satisfies $\tena{q}(0)=\tena{q}^0$ and $\tena{q}(t)\in K$ for all $t$. There exist $\tena{\xi}_A,\tena{\xi}_B\in \mathrm{L}^2(0,T;\mathcal{R}^m)$ such that, almost everywhere,
\[
\dot{\tena{q}}(t)
=
\mathrm D_{\tena{\xi}}R_A^*(-\tena{\xi}_A(t))+\mathrm D_{\tena{\xi}}R_B^*(-\tena{\xi}_B(t)),\qquad
\tena{\xi}_A(t),\tena{\xi}_B(t)\in\mathrm D_{\tena{q}}e(t,\tena{q}(t))+N_K(\tena{q}(t)),
\]
which is thanks to \eqref{eq:main-R_A-dual}--\eqref{eq:main-R_B-dual} equivalent to
\begin{align*}
    \dot{\tena{q}}(t)
    =
    \mathrm D_{\tena{\xi}}R_\mathrm{eff}^*(-\tena{\xi}_\mathrm{eff}(t)),
    \qquad
    \tena{\xi}_\mathrm{eff}(t)
    =
    \big(
        [\tena{\xi}_A]_1(t),[\tena{\xi}_B]_2(t)
    \big)
    \in
    (\partial_{\tena{q}_1} E \times \partial_{\tena{q}_2} E)
    (t,\tena{q}(t)).
\end{align*}
The force selections have the following characterization.
\begin{enumerate}
\item \emph{Interior evolution.} For almost every $t$ with $\tena{q}(t)\in\inter K$, both force selections equal $\mathrm D_{\tena{q}}e(t,\tena{q}(t))$, and
\[
    \dot{\tena{q}}(t)
    =
    \mathrm D_{\tena{\xi}}R_\mathrm{eff}^*
    (-D_{\tena{q}}e(t,\tena{q}(t)))
    \qquad
    \Longleftrightarrow
    \qquad
    0
    =
    \mathrm D_{\dot{\tena{q}}}R_{\mathrm{eff}}(\dot{\tena{q}}(t))
    +
    \mathrm D_{\tena{q}}e(t,\tena{q}(t)).
\]
\item \emph{Boundary evolution.} On either boundary component, let $\tena{n}$ be its outward unit normal. For almost every time spent on that component, it holds that
\[
\dot{\tena{q}}\cdot\tena{n}=0,\qquad
\tena{\xi}_A=\mathrm D_{\tena{q}}e+\lambda_A\tena{n},\qquad
\tena{\xi}_B=\mathrm D_{\tena{q}}e+\lambda_B\tena{n},\qquad \lambda_A,\lambda_B\geq0.
\]
Moreover, the Lagrange multipliers $\lambda_A, \lambda_B$ are determined as follows:
\begin{enumerate}
\item If $\mathrm D_{\tena{\xi}}R_A^*(-\mathrm D_{\tena{q}}e)\cdot\tena{n}\geq0$ and $\mathrm D_{\tena{\xi}}R_B^*(-\mathrm D_{\tena{q}}e)\cdot\tena{n}\geq0$, each reaction removes the normal motion of its own block so that
\[
\mathrm D_{\tena{\xi}}R_A^*(-\tena{\xi}_A)\cdot\tena{n}=0,\qquad
\mathrm D_{\tena{\xi}}R_B^*(-\tena{\xi}_B)\cdot\tena{n}=0.
\]
The uniquely selected multipliers are
\[
    \lambda_A=\frac{\mathrm D_{\tena{\xi}}R_A^*(-\mathrm D_{\tena{q}}e)\cdot\tena{n}}{\mathrm D_{\tena{\xi}}R_A^*(\tena{n})\cdot\tena{n}},\qquad
    \lambda_B=\frac{\mathrm D_{\tena{\xi}}R_B^*(-\mathrm D_{\tena{q}}e)\cdot\tena{n}}{\mathrm D_{\tena{\xi}}R_B^*(\tena{n})\cdot\tena{n}}.
\]
The block velocities may retain tangential components.
\item If $\mathrm D_{\tena{\xi}}R_A^*(-\mathrm D_{\tena{q}}e)\cdot\tena{n}<0$ and $\mathrm D_{\tena{\xi}}R_B^*(-\mathrm D_{\tena{q}}e)\cdot\tena{n}\geq0$, the inward-moving first block is unopposed:
\[
\lambda_A=0,\qquad \tena{\xi}_A=\mathrm D_{\tena{q}}e,\qquad
\lambda_B=\frac{\bigl(\mathrm D_{\tena{\xi}}R_A^*(-\mathrm D_{\tena{q}}e)+\mathrm D_{\tena{\xi}}R_B^*(-\mathrm D_{\tena{q}}e)\bigr)\cdot\tena{n}}{\mathrm D_{\tena{\xi}}R_B^*(\tena{n})\cdot\tena{n}}.
\]
The second multiplier enforces tangency of the \emph{total} velocity. If the second block points inward and the first outward, the roles reverse.

\item Both unconstrained block velocities cannot point strictly inward on a set of times of positive measure, but they can do so when the trajectory leaves the boundary.
\end{enumerate}

\end{enumerate}

In summary, in case 2.(a) the two processes evolve independently as far as the constraints allow them;
in some situations, as in the toy problem, the rate vanishes,
even when a joint movement of the two processes would decrease the free energy of the system, while still staying in $K$.
In case 2.(b) the two processes are interconnected.
The state evolves even when only one of the processes is activated,
meaning its driving force can move it without leaving the set $K$.
The other process, although not activated on its own, then 'returns' the state back on the boundary $\partial K$,
leading to an effective tangential movement along $\partial K$.
In this mixed mode, the activation of one compensates for the inactivity of the other.

\section{Proofs}
\label{sec:proof}

\subsection{Discrete Estimates and Compactness}
\label{subsec:discr-est}

Recall the two AMS minimizations: At each time $t_n$, they read
\begin{align}
    \label{eq:proofs-AMS1}
\tena{q}^{n-1/2}_\tau
&=\argmin_{\tena{q}\in K}
\left\{E(t_n,\tena{q})+\tau R_A\left(\frac{\tena{q}-\tena{q}^{n-1}_\tau}{\tau}\right)\right\},\\
\tena{q}^{n}_\tau
&=\argmin_{\tena{q}\in K}
\left\{E(t_n,\tena{q})+\tau R_B\left(\frac{\tena{q}-\tena{q}^{n-1/2}_\tau}{\tau}\right)\right\}.
    \label{eq:proofs-AMS2}
\end{align}
Due to coercivity and strict convexity both problems possess a unique minimizer.
Denote
\[
\tilde{\tena{v}}_\tau=\frac{\tena{q}^{n-1/2}_\tau-\tena{q}^{n-1}_\tau}{\tau},\qquad
\bar{\tena{v}}_\tau=\frac{\tena{q}^{n}_\tau-\tena{q}^{n-1/2}_\tau}{\tau}
\quad\text{on }(t_{n-1},t_n],
\]
and use $\tena{q}^{n-1}_\tau$ as a competitor in \eqref{eq:proofs-AMS1}
and $\tena{q}^{n-1/2}_\tau$ in \eqref{eq:proofs-AMS2} to obtain
\begin{align} \label{eq:proofs-E-comp}
    E(t_n,\tena{q}^{n-1/2}_\tau)
    +
    \tau R_A(\tilde{\tena{v}}_\tau)
    \leq
    E(t_n,\tena{q}^{n-1}_\tau),
    \qquad
    E(t_n,\tena{q}^{n}_\tau)
    +
    \tau R_B(\bar{\tena{v}}_\tau)
    \leq
    E(t_n,\tena{q}^{n-1/2}_\tau).
\end{align}
Summing these inequalities over $n$ yields
\begin{align}
    \label{eq:proofs-E-bound}
    E(t_n,\tena{q}^{n}_\tau)
    \leq
    E(t_n,\tena{q}^{n}_\tau)
    +
    \int_0^{t_n}
    \bigl(
        R_A(\tilde{\tena{v}}_\tau)
        +
        R_B(\bar{\tena{v}}_\tau)
    \bigr)\,\mathrm dt
    \leq
    E(0,\tena{q}^0)
    +
    \int_0^{t_n}
        \partial_t E(t,\underline{\tena{q}}_\tau(t))
    \,\mathrm dt.
\end{align}
For almost every $t \in (0,T)$ and every $\tena{q}\in K$
we have for the power on the right hand side
\[
\partial_tE(t,\tena{q})=-\tenb{A}(\tena{q}-\tena{q}_{\mathrm D}(t))\cdot\dot{\tena{q}}_{\mathrm D}(t),\qquad
|\partial_tE(t,\tena{q})|\leq C(E(t,\tena{q})+1),
\]
with the constant independent of the time step and the state;
this estimate follows from the positive definiteness of $\tenb{A}$ and the Lipschitz property of the loading $\tena{q}_D$.
With this bound of the power we can apply
the scalar Gronwall inequality to \eqref{eq:proofs-E-bound}
for $s\in[t_{n-1},t_n]$,
that also holds for $E+1$,
and obtain by iteration
\[
    E(t_n,\tena{q}^{n}_\tau)+1
    \leq
    e^{C\tau}\bigl(E(t_{n-1},\tena{q}^{n-1}_\tau)+1\bigr)
    \leq
    e^{Ct_n}\bigl(E(0,\tena{q}^0)+1\bigr)
    \leq
    e^{CT}\bigl(E(0,\tena{q}^0)+1\bigr);
\]
the bound for $E(t_n,\tena{q}^{n-1/2}_\tau)$ follows from the first substep comparison in \eqref{eq:proofs-E-comp}.
Since $E\geq0$, we additionally have that
\[
\int_0^T\bigl(R_A(\tilde{\tena{v}}_\tau)+R_B(\bar{\tena{v}}_\tau)\bigr)\,\mathrm dt\leq C,
\]
and due to the positive definiteness of $\tenb{B}_{11}$ and $\tenb{B}_{22}$ it holds
\[
    \|\dot{\hat{\tena{q}}}_\tau\|^2_{\mathrm{L}^2}
    =
    \|\tilde{\tena{v}}_\tau\|^2_{\mathrm{L}^2}
    +
    \|\bar{\tena{v}}_\tau\|^2_{\mathrm{L}^2}
    \leq C.
\]
From these bounds the following H\"older continuity
of the interpolants follows
\[
|\tena{q}^{n-1/2}_\tau-\tena{q}^{n-1}_\tau|
\leq\tau^{1/2}\left(\int_{t_{n-1}}^{t_n}|\tilde{\tena{v}}_\tau|^2\,\mathrm dt\right)^{1/2}
\leq C\tau^{1/2}, \qquad |\hat{\tena{q}}_\tau(t)-\hat{\tena{q}}_\tau(s)|\leq C|t-s|^{1/2}.
\]

In summary, we have that 
\begin{align*}
    \|\bar{\tena{q}}_\tau\|_{\infty} \leq C,
    \quad
    \|\tilde{\tena{q}}_\tau\|_{\infty} \leq C,
    \quad
    \|\underline{\tena{q}}_\tau\|_{\infty} \leq C,
    \quad
    \| \bar{\tena{v}}_\tau \|_2 \leq C,
    \quad
    \| \tilde{\tena{v}}_\tau \|_2 \leq C,
    \quad
    \| \dot{\hat{\tena{q}}}_\tau \|_2 \leq C,
\end{align*}
as well as
\begin{align*}
    \| \bar{\tena{q}}_\tau - \tilde{\tena{q}}_\tau \|_\infty
    \leq C \tau^{\frac{1}{2}},
    \qquad
    \| \tilde{\tena{q}}_\tau - \underline{\tena{q}}_\tau \|_\infty
    \leq C \tau^{\frac{1}{2}}.
\end{align*}

\subsection{Euler--Lagrange Equations and Conservative Forces}
\label{eq:subsec-EL}
We next derive the force equations and bounds needed to pass to the limit. The Euler--Lagrange equations associated with
\eqref{eq:proofs-AMS1} and \eqref{eq:proofs-AMS2} read as 
\begin{equation}
\label{disc-EL}
    0
    =
    \tenb{B}_{11}[\tilde{\tena{v}}_\tau]_1
    +
    \mathrm D_{\tena{q}_1}e(t_n,\tilde{\tena{q}}_\tau)
    +
    \lambda^{n-1/2}_\tau\tena{n}_1,
    \qquad
    0
    =
    \tenb{B}_{22}[\bar{\tena{v}}_\tau]_2
    +
    \mathrm D_{\tena{q}_2}e(t_n,\bar{\tena{q}}_\tau)
    +
    \lambda^n_\tau\tena{n}_2,
    \quad
    \text{on } t \in (t_{n-1}, t_n],
\end{equation}
where $\tena{n} = (\tena{n}_1, \tena{n}_2)$
denotes the outward unit normal of either flat component of $\partial K$ containing the substep endpoints $\tilde{\tena{q}}_\tau$ and $\bar{\tena{q}}_\tau$ respectively,
and $\lambda^{n-1/2}_\tau,\, \lambda^n_\tau \geq 0$
are the corresponding Lagrange multipliers.
Note that either $\tena{n}=\tena{a}$, $\tena{n}=-\tena{a}$,
or at an interior endpoint the multiplier is zero.

On $(t_{n-1},t_n]$ we define the conservative force interpolants
\begin{align}
    \label{discIncl}
    \tena{\xi}_{A,\tau}
    :=
    \mathrm D_{\tena{q}}e(t_n,\tilde{\tena{q}}_\tau)
    +
    \lambda^{n-1/2}_\tau\tena{n}
    \in
    \partial_{\tena{q}}E(t_n,\tilde{\tena{q}}_\tau),
    \qquad
    \tena{\xi}_{B,\tau}
    :=
    \mathrm D_{\tena{q}}e(t_n,\bar{\tena{q}}_\tau)
    +
    \lambda^n_\tau\tena{n}
    \in
    \partial_{\tena{q}}E(t_n,\bar{\tena{q}}_\tau),
\end{align}
and also the  interpolants of multipliers $\lambda_{A,\tau} := \lambda^{n-1/2}_\tau, \lambda_{B,\tau} := \lambda^n_\tau \geq 0$.
Notice that the interpolants of the conservative forces are evaluated at \emph{different states}.
Because $[\tilde{\tena{v}}_\tau]_2=\tena{0}$ and $[\bar{\tena{v}}_\tau]_1=\tena{0}$ we may rewrite \eqref{disc-EL} using the driving force interpolants as
\[
    \tilde{\tena{v}}_\tau
    =
    \mathrm D_{\tena{\xi}}R_A^*(-\tena{\xi}_{A,\tau}),
    \qquad
    \bar{\tena{v}}_\tau
    =
    \mathrm D_{\tena{\xi}}R_B^*(-\tena{\xi}_{B,\tau}).
\]
We can express each Lagrange multiplier from \eqref{disc-EL}
by testing the equations with $\tena{n}_1$ and $\tena{n}_2$
respectively,
and hence we obtain
\[
    0
    \leq
    \lambda^{n-1/2}_\tau
    \leq
    \frac
    {
        \|\tenb{B}_{11}\|\,|[\tilde{\tena{v}}_\tau]_1|
        +
        |\mathrm D_{\tena{q}_1}e(t_n,\tilde{\tena{q}}_\tau)|
    }
    {|\tena{n}_1|},
    \qquad
    0
    \leq
    \lambda^{n}_\tau
    \leq
    \frac
    {
        \|\tenb{B}_{22}\|\,|[\bar{\tena{v}}_\tau]_2|
        +
        |\mathrm D_{\tena{q}_2}e(t_n,\bar{\tena{q}}_\tau)|
    }
    {|\tena{n}_2|}.
\]
Given the a priori bounds from previous subsection we may conclude
\[
    \|\tena{\xi}_{A,\tau}\|_{\mathrm{L}^2(0,T;\mathcal{R}^m)}
    +
    \|\tena{\xi}_{B,\tau}\|_{\mathrm{L}^2(0,T;\mathcal{R}^m)}
    \leq
    C.
\]
We stress that $R^*_A$ and $R^*_B$ are coercive only in their
first or second block, respectively,
which suffices to bound $\tena{\xi}_{\mathrm{eff},\tau} := ([\tena{\xi}_{A,\tau}]_1,[\tena{\xi}_{B,\tau}]_2)$.
However, thanks to the special structure of $\partial_{\tena{q}}E$ we could bound both components
of $\tena{\xi}_{A,\tau}$ and $\tena{\xi}_{B,\tau}$.

\subsection{Convergence of the States, Forces, and Equations}

The estimates of Sections~\ref{subsec:discr-est} and~\ref{eq:subsec-EL} yield, for a non-relabeled subsequence, the existence of $\tena{q}, \tena{\xi}_A,\tena{\xi}_B$ such that 
\begin{align*}
\hat{\tena{q}}_\tau&\rightharpoonup\tena{q}
&&\text{in }\mathrm{W}^{1,2}(0,T;\mathcal{R}^m),\\
\hat{\tena{q}}_\tau,\ \underline{\tena{q}}_\tau,\ \tilde{\tena{q}}_\tau,\ \bar{\tena{q}}_\tau
&\longrightarrow\tena{q}&&\text{uniformly on }[0,T],\\
\tena{\xi}_{A,\tau}&\rightharpoonup\tena{\xi}_A,\qquad
\tena{\xi}_{B,\tau}\rightharpoonup\tena{\xi}_B
&&\text{in }\mathrm{L}^2(0,T;\mathcal{R}^m).
\end{align*}
Also $\tena{q}(0) = \tena{q}^0$ and $\tena{q}(t) \in K$ since the admissible set is closed.

Write $t_\tau(t)=t_n$ on $(t_{n-1},t_n]$.
For every $0 \leq \varphi \in \mathrm{L}^\infty(0,T)$ and $\tena{p}\in \mathrm{L}^2(0,T;\mathcal{R}^m)$ with $\tena{p}(t)\in K$ almost everywhere, the discrete subgradient inequality gives
\[
\int_0^T E(t_\tau,\tena{p}(t)) \varphi(t) \,\mathrm dt
\geq
\int_0^T E(t_\tau,\tilde{\tena{q}}_\tau(t)) \varphi(t) \,\mathrm dt
+
\int_0^T\tena{\xi}_{A,\tau}(t)\cdot(\tena{p}(t)-\tilde{\tena{q}}_\tau(t)) \varphi(t) \,\mathrm dt.
\]
As $\tena{p}\in K$ and $\tilde{\tena{q}}_\tau \in K$ for a.a. times we can actually set $E=e$ in these integrals. The quadratic form of $e$ and the uniform convergence of the loading imply convergence of the left-hand side. On the right, lower semi-continuity of the energy integral and weak convergence of the forces, together with strong convergence of the states, yield
\[
\int_0^T E(t,\tena{p}(t)) \varphi(t) \,\mathrm dt
\geq
\int_0^T E(t,\tena{q}(t)) \varphi(t) \,\mathrm dt
+
\int_0^T\tena{\xi}_A(t)\cdot(\tena{p}(t)-\tena{q}(t)) \varphi(t) \,\mathrm dt;
\]
a similar inequality can be obtained for $\tena{\xi}_B$ so that, having $\varphi \geq 0$ arbitrary,
\[
    \tena{\xi}_A(t),\tena{\xi}_B(t)\in\partial_{\tena{q}}E(t,\tena{q}(t))
    \quad\text{almost everywhere in }(0,T).
\]
This implies that there exist $\lambda_A,\lambda_B \in \mathrm{L}^2(0,T)$ such that $\lambda_A,\lambda_B\geq0$ a.e. in $(0,T)$ for which
\begin{equation}
\tena{\xi}_A=\mathrm D_{\tena{q}}e+\lambda_A\tena{n},\qquad
\tena{\xi}_B=\mathrm D_{\tena{q}}e+\lambda_B\tena{n},\qquad
\qquad \text{a.e. in }(0,T)
\label{conv-forceBal}
\end{equation}

Since $\mathrm D_{\tena{\xi}}R_A^*$ and $\mathrm D_{\tena{\xi}}R_B^*$ are linear, the discrete rate equations pass directly to the weak limit:
\[
\tilde{\tena{v}}_\tau\rightharpoonup\mathrm D_{\tena{\xi}}R_A^*(-\tena{\xi}_A),\qquad
\bar{\tena{v}}_\tau\rightharpoonup\mathrm D_{\tena{\xi}}R_B^*(-\tena{\xi}_B)
\quad\text{in }\mathrm{L}^2(0,T;\mathcal{R}^m).
\]
Using $\dot{\hat{\tena{q}}}_\tau=\tilde{\tena{v}}_\tau+\bar{\tena{v}}_\tau$, we obtain
\begin{align}
    \label{eq:proofs-rate-eq}
    \dot{\tena{q}}(t)=\mathrm D_{\tena{\xi}}R_A^*(-\tena{\xi}_A(t))+\mathrm D_{\tena{\xi}}R_B^*(-\tena{\xi}_B(t)).
\end{align}

\subsection{Boundary Selection for the Constrained Theorem}
It remains to prove the boundary behavior statements in Theorem 4.2. Fix either boundary face $\Gamma \subset \partial K$
and denote its outward unit normal by $\tena{n}$.
Let
\begin{align*}
    M
    :=
    \left\{
        t \in (0,T): \, \tena{q}(t) \in \Gamma
    \right\}
\end{align*}
Since an absolutely continuous function has derivative zero almost everywhere on each level set, we know that 
\begin{equation}
     0
    =
    \dot{\tena{q}}\cdot\tena{n}
    =
    \bigl(
        \mathrm D_{\tena{\xi}}R_A^*(-\tena{\xi}_A)
        +
        \mathrm D_{\tena{\xi}}R_B^*(-\tena{\xi}_B)
    \bigr)
    \cdot
    \tena{n}
    \quad
    \text{almost everywhere on } M.
    \label{zero-derM}
\end{equation}
Thanks to the uniform convergence of states and fixed width of the strip $K$
the normal vector $\tena{n}$ is constant for each time,
provided $\tau$ is sufficiently small.

It is our goal to characterize the boundary behavior in terms of the smooth part of the energy.
As suggested by the toy problem, the relevant quantities are the normal components of the unconstrained block velocities,
\( \mathrm D_{\tena{\xi}}R_A^*(-\mathrm D_{\tena q}e)\cdot\tena n \)
and
\( \mathrm D_{\tena{\xi}}R_B^*(-\mathrm D_{\tena q}e)\cdot\tena n \).
Their signs indicate whether each block, if there would not be a constraint reaction present, would move outward, inward, or tangentially to the chosen boundary component. We distinguish the four corresponding sign combinations below and show how they determine the two constraint multipliers:
\begin{align*}
    M_1
    &=
    \{t\in M:\mathrm D_{\tena{\xi}} R_A^*(-\mathrm D_{\tena{q}}e)\cdot\tena{n}\geq0,\ 
    \mathrm D_{\tena{\xi}}R_B^*(-\mathrm D_{\tena{q}}e)\cdot\tena{n}\geq0\},\\
    M_2&=\{t\in M:\mathrm D_{\tena{\xi}}R_A^*(-\mathrm D_{\tena{q}}e)\cdot\tena{n}<0,\ 
    \mathrm D_{\tena{\xi}} R_B^*(-\mathrm D_{\tena{q}}e)\cdot\tena{n}\geq0\},\\
    M_3&=\{t\in M:\mathrm D_{\tena{\xi}} R_A^*(-\mathrm D_{\tena{q}}e)\cdot\tena{n}\geq0,\ 
    \mathrm D_{\tena{\xi}} R_B^*(-\mathrm D_{\tena{q}}e)\cdot\tena{n}<0\},\\
    M_4&=\{t\in M:\mathrm D_{\tena{\xi}} R_A^*(-\mathrm D_{\tena{q}}e)\cdot\tena{n}<0,\ 
    \mathrm D_{\tena{\xi}} R_B^*(-\mathrm D_{\tena{q}}e)\cdot\tena{n}<0\}.
\end{align*}

On \(M_1\), both unconstrained block velocities have non-negative normal components. We show that the same holds for \(\tena v_A=\mathrm D_{\tena{\xi}}R_A^*(-\tena\xi_A)\) and \(\tena v_B=\mathrm D_{\tena{\xi}}R_B^*(-\tena\xi_B)\). To this end, we need to argue from the discrete system: given a fixed \(\varepsilon>0\), uniform convergence of the states gives that
\[
\mathrm D_{\tena{\xi}}R_A^*(-\mathrm D_{\tena q}e(t_n,\tilde{\tena q}_\tau))\cdot\tena n
\geq-\varepsilon
\quad\text{on }M_1
\]
for all sufficiently small \(\tau\). If \(\tilde{\tena q}_\tau(t)\in\inter K\), its multiplier vanishes and so it follows from \eqref{discIncl} that \(\tilde{\tena v}_\tau(t)\cdot\tena n\geq-\varepsilon\). If \(\tilde{\tena q}_\tau(t)\) lies on the chosen boundary component, it must hold 
\begin{equation}
\tilde{\tena v}_\tau(t)\cdot\tena n
=\frac{(\tilde{\tena q}_\tau(t)-\underline{\tena q}_\tau(t))\cdot\tena n}{\tau}
\geq0,
\label{disc-BDvelocity}
\end{equation}
because \(\underline{\tena q}_\tau(t)\) must be contained in $K$. Therefore,  \(\tilde{\tena v}_\tau(t) \cdot \tena n\geq-\varepsilon\) for a.a. $t \in M_1$; for the second substep, the same reasoning applies to \(\bar{\tena q}_\tau\). For any non-negative \(\varphi\in L^\infty(0,T)\), we thus have
\[
\int_{M_1}(\tilde{\tena v}_\tau(t) \cdot\tena n)\varphi(t)\,\mathrm dt
\geq-\varepsilon\int_{M_1}\varphi(t)\,\mathrm dt.
\]
First letting \(\tau\to0\), using weak convergence of the discrete velocities, and then letting \(\varepsilon\downarrow0\), we obtain \(\tena v_A\cdot\tena n\geq0\) a.e. on \(M_1\).
Analogously, \(\tena v_B\cdot\tena n\geq0\).
Since their sum equals \(\dot{\tena q}\cdot\tena n=0\) a.e. on this set,
we have
\(\tena v_A\cdot\tena n = \tena v_B\cdot\tena n = 0\)
a.e. in $M_1$.
Using these two constraints we can express from the rate equation \eqref{eq:proofs-rate-eq}
and the representation of driving forces
\eqref{conv-forceBal} the two Lagrange multipliers
\[
    \lambda_A=\frac{\mathrm D_{\tena{\xi}}R_A^*(-\mathrm D_{\tena{q}}e)\cdot\tena{n}}{\mathrm D_{\tena{\xi}}R_A^*(\tena{n})\cdot\tena{n}},\qquad
    \lambda_B=\frac{\mathrm D_{\tena{\xi}}R_B^*(-\mathrm D_{\tena{q}}e)\cdot\tena{n}}{\mathrm D_{\tena{\xi}}R_B^*(\tena{n})\cdot\tena{n}}.
\]
The denominators are positive thanks to positive definiteness of the active blocks $(\tenb{B}_{11})^{-1}$, $(\tenb{B}_{22})^{-1}$
and that $\tena n_i\neq0$, $i=1,2$.
This proves the case (a) of Theorem 4.2.

\bigskip

On $M_2$, $\mathrm D_{\tena{\xi}}R_A^*(-\mathrm D_{\tena{q}}e)\cdot\tena{n}<0$ implies that $\lambda_A =0$. To see this we argue again from the discrete system: 
Fix some $\varepsilon>0$ and restrict attention to those times in $M_2$
for which we have that 
\[
\mathrm D_{\tena{\xi}}R_A^*(-\mathrm D_{\tena{q}}e(t,\tena{q}(t)))
\cdot\tena{n}\leq-\varepsilon;
\]
we call this set $M_{2,\varepsilon} \subset M_2$. Uniform convergence of states and continuity of $\mathrm{D}_{\tena{q}} e$ assert that
\[
\mathrm D_{\tena{\xi}}R_A^*(-\mathrm D_{\tena{q}}e(t_n,\tilde{\tena{q}}_\tau))
\cdot\tena{n}\leq-\varepsilon/2
\]
on $M_{2,\varepsilon}$ for sufficiently small $\tau$.
From the discrete Euler--Lagrange equations
\eqref{disc-EL} we thus conclude that
\[
\tilde{\tena{v}}_\tau\cdot\tena{n}
=
\mathrm D_{\tena{\xi}}R_A^*(-\mathrm D_{\tena{q}}e(t_n,\tilde{\tena{q}}_\tau))
\cdot\tena{n}
-\lambda_{A,\tau}\mathrm D_{\tena{\xi}}R_A^*(\tena{n})\cdot\tena{n}
\leq-\varepsilon/2<0,
\]
because $\lambda_{A,\tau}\geq0$ and
$\mathrm D_{\tena{\xi}}R_A^*(\tena{n})\cdot\tena{n}>0$; this implies that $\tilde{\tena{q}}_\tau$ must lie in the interior of $K$ for $t \in M_{2,\varepsilon}$ because if it were not the case \eqref{disc-BDvelocity} had to hold and this is in contradiction to $\tilde{\tena{v}}_\tau\cdot\tena{n} \leq -\varepsilon/2$.
Thus, we have on $M_{2,\varepsilon}$ that 
\[
\lambda_{A,\tau}=0,\qquad
\tena{\xi}_{A,\tau}
=\mathrm D_{\tena{q}}e(t_n,\tilde{\tena{q}}_\tau).
\]
Passing to the limit $\tau\to0$ similarly as above 
gives $\tena{\xi}_A=\mathrm D_{\tena{q}}e$, and therefore
$\lambda_A=0$, almost everywhere on $M_{2,\varepsilon}$.

Moreover, as $\varepsilon$ was arbitrary, the claim extends to the whole of $M_2$.
Using the constraint $ 0=\dot{\tena{q}}\cdot\tena{n}$,
the rate equation \eqref{eq:proofs-rate-eq}, and the representation of $\tena{\xi}_B$ we conclude
\[
    \lambda_B
    =
    \frac
    {
        \bigl(
            \mathrm D_{\tena{\xi}}R_A^*(-\mathrm D_{\tena{q}}e)
            +
            \mathrm D_{\tena{\xi}}R_B^*(-\mathrm D_{\tena{q}}e)
        \bigr)
        \cdot
        \tena{n}
    }
    {
        \mathrm D_{\tena{\xi}}R_B^*(\tena{n})\cdot\tena{n}
    }.
\]

Notice that the case of $M_3$ is symmetric to $M_2$ with just reversed roles.
This proves case (b) of the boundary characterization
in Theorem~4.2.

\bigskip
It remains to establish that $M_4$ is of zero measure.
To this end, we argue on $M_4$ from the rate equation
\eqref{eq:proofs-rate-eq} directly to see that 
\[
    \dot{\tena{q}}\cdot\tena{n}
    =
    \bigl(
    \mathrm D_{\tena{\xi}}R_A^*(-\mathrm D_{\tena{q}}e)
    +\mathrm D_{\tena{\xi}}R_B^*(-\mathrm D_{\tena{q}}e)
    \bigr)\cdot\tena{n}
    -\lambda_A\mathrm D_{\tena{\xi}}R_A^*(\tena{n})\cdot\tena{n}
    -\lambda_B\mathrm D_{\tena{\xi}}R_B^*(\tena{n})\cdot\tena{n}
    <0,
\]
where the positive definiteness of $\tenb{B}_{11}$ and $\tenb{B}_{22}$ together with non-negativity of the Lagrange multipliers was used.
This contradicts $\dot{\tena{q}}\cdot\tena{n}=0$, which holds
almost everywhere at boundary times. Consequently, the measure of $M_4$ is zero.

\section{Conclusions and Outlook}
\label{sec:conclusions}

Staggered solution procedures can be employed to make computational treatment of problems with specifically interlinked subsystems feasible. However, separated treatment of macroscopically simultaneous processes can also be beneficial for setting their relations of inter(in)dependence and contingency. For instance, incorporating AMS into the constitutive update procedure allows plausible reconstruction of a complex interplay of microstructural processes in NiTi shape memory alloys. Namely, separation of (constrained) minimization processes ensures that martensite is not induced prematurely by a false energy coupling between transformation and plasticity processes.

Whereas the motivation and numerical treatment of the corresponding \emph{time-discretized} problem formulation can be justified by physical intuition, identification of its continuous counterpart requires rigorous analysis.
Hence, for a simplified setting specified above, we show that a corresponding continuous constitutive evolution law can be recovered from the time-discretized formulation and contrast the evolution in the interior of the admissible set and on its boundaries. Depending on the energy landscape, the state at the boundary may, loosely speaking, (i) remain trapped in a fixed position on the boundary, (ii) exhibit an effectively tangential movement along the boundary, or (iii) leave the boundary towards the interior; in cases (i)-(ii), the normal component of the solution velocity with respect to the boundary is always zero.

Returning to the modeling of NiTi, we find that the effectively tangential movement along the boundary is of particular interest. Although such movement implies that no phase transformation occurs macroscopically, $\lambda = \lambda_\textnormal{fw} - \lambda_\textnormal{rev} = const.$, additional dissipative processes linked to either the forward or reverse half-step may proceed, and the corresponding internal variable may evolve. This is the case of plastic deformation induced by martensitic transformation in NiTi as described in \cite{SIT-SED-18, HEL-SED-19}.

Let us return to the simplifications of the general setting, which were adopted in the main theorems.
We chose a domain $K$ whose normal vector is constant on each component. One possible generalization would be to consider \emph{non-affine constraints} (e.g., circles imposed by norms) on internal variables, for which the normal vector on $\partial K$ varies smoothly; domains $K$ with edges or corners in the phase space would require a more detailed study. Second, as we wanted to focus on the impact of AMS on the constraints, we considered \emph{quadratic} dissipation potentials, which allowed us to identify some weak limits easily. Nevertheless, as \emph{non-smooth dissipation potentials} are crucial for modeling of a wide class of activated processes (e.g., the martensitic phase transformation, reorientation and plasticity in NiTi alloys), we plan to address them in future work;
as we do for unidirectional constraints.
Finally, it would also be interesting to consider other \emph{non-smooth energies}
than indicator functions,
one example being energies of the form
$E(t, \tena{q}) =\min \{ E_1(t,\tena{q}), E_2(t, \tena{q}) \}$, which are common in phase transition models. However, these are inherently non-convex and would require more general notions of differentiability.


\section*{Acknowledgements}
This work has been financially supported by the Charles University [Programme UNCE/24/SCI/005],
the Czech Science Foundation [Project No. 24-10366S] and by 
the Operational Programme Johannes Amos Comenius of the Ministry of Education, Youth and Sports of the Czech Republic, within the frame of project Ferroic Multifunctionalities (FerrMion) [CZ.02.01.01/00/22\_008/0004591], co-funded by the European Union.

\section*{Data and software availability}

The simulation scripts used in the toy problem to produce data visualized in figures are openly available in the Zenodo repository at \url{https://doi.org/10.5281/zenodo.24938795}.

\tmappendix 
\section*{Appendix}

\subsection{Background on Convex Analysis} \label{app:convex}

Here we collect the needed notions from convex analysis (see \cite{Rockafellar1970}).

\paragraph{Convex subdifferential.}
    Let $g:\mathcal{R}^m\to\mathcal{R}\cup\{+\infty\}$ be proper, lower semicontinuous, and convex, and let $\tena{q}$ belong to its effective domain (i.e., the set in which $\{g<+\infty\}$).  
    We say that $\tena{\xi} \in \mathcal{R}^m$ is a \emph{subgradient} of $g$ at a point
    $ \tena{q} \in \mathcal{R}^m$ if
    \begin{align*}
        \forall \tena{v} \in \mathcal{R}^m: \quad
        g(\tena{q} + \tena{v} )
        \geq
        g(\tena{q} ) + \tena{\xi} \cdot \tena{v}.
    \end{align*}
    The set $\partial_{\tena{q}} g(\tena{q})$ of all subgradients of $g$ at the point $\tena{q} $
    is called the \emph{subdifferential}. Geometrically, the subdifferential contains all the slopes $\tena{\xi}$ of affine functions that support $g$ in the point $\tena{q}$ from below. If $g$ is differentiable at $\tena{q}$, the subdifferential consists only of its gradient.
    
    We say that $\xi_i \in \mathcal{R}$, $i = 1,\ldots,m$,
    is a \emph{partial subgradient} of $g$
    (w.r.t. the $i$-th coordinate) at a point
    $ \tena{q} \in \mathcal{R}^m$ if
    \begin{align*}
        \forall t \in \mathcal{R}: \quad
        g(\tena{q} + t\tena{e}_i ) \geq g(\tena{q} )
        +
        \xi_i t.
    \end{align*}
    The set $\partial_{q_i} g(\tena{q})$
    of all partial subgradients of $g$
    (w.r.t. the $i$-th coordinate) at the point $\tena{q} $
    is called the \emph{partial subdifferential} with respect to the $i$-th coordinate, where $\tena{e}_i$ is the corresponding coordinate vector.
Every full subgradient gives a partial subgradient in each coordinate. The converse, however, need not hold: partial subgradients obtained by varying one coordinate at a time need not be the components of a single full subgradient.
Partial subdifferential with respect to blocks are defined analogously.

\paragraph{Monotonicity.} 
Adding the subgradient inequalities at two points shows that the convex subdifferential is monotone. More precisely,
\begin{align*}
    \forall \tena{\xi}_1 \in \partial_{\tena{q}}g(\tena{q}_1),\
    \forall \tena{\xi}_2 \in \partial_{\tena{q}}g(\tena{q}_2):
    \quad
    (\tena{\xi}_1 - \tena{\xi}_2)
    \cdot
    (\tena{q}_1 - \tena{q}_2)
    \geq
    0.
\end{align*}
If the function $g$ is strictly convex, the subdifferential is strictly monotone, meaning that, for the same choices of subgradients,
\begin{align*}
    (\tena{\xi}_1 - \tena{\xi}_2)
    \cdot
    (\tena{q}_1 - \tena{q}_2)
    =
    0
    \quad
    \Longrightarrow
    \quad
    \tena{q}_1 = \tena{q}_2.
\end{align*}

\paragraph{Indicator function and normal cone.} 
The indicator function of a convex, closed set
$K \subset \mathcal{R}^m$ is
\begin{align*}
    I_K(\tena{q})
    =
    \begin{cases}
        0 & \text{if } \tena{q} \in K, \\
        +\infty & \text{if } \tena{q} \notin K.
    \end{cases}
\end{align*}
The function $I_K$ is  convex and lower semicontinuous
and, at $\tena{q}\in K$, its subdifferential is the normal cone of the set $K$:
\begin{align*}
    \tena{\xi}
    \in
    \partial_{\tena{q}}I_K(\tena{q})
    =
    N_K(\tena{q})
    \quad
    \Leftrightarrow
    \quad
    \forall \tilde{\tena{q}} \in K:
    \
    \tena{\xi} \cdot (\tilde{\tena{q}} - \tena{q})
    \leq
    0.
\end{align*}

In the interior of $K$, the normal cone is $\{0\}$. At the boundary, it describes the outward reaction forces associated with the constraint. In particular, if the boundary of $K$ is smooth at the point $\tena{q}$ then the normal cone consists of all non-negative multiples of every outward unit normal at the point $\tena{q}$.

\paragraph{Legendre--Fenchel transform.}
In this work, we will often use the convex conjugate of a proper, lower semicontinuous, convex dissipation potential $R:\mathcal{R}^m \to [0,+\infty]$ defined by
\begin{align*}
    R^*(\tena{\xi})
    =
    \sup_{\dot{\tena{q}}}
    \left\{
        \tena{\xi} \cdot \dot{\tena{q}}
        -
        R(\dot{\tena{q}})
    \right\}.
\end{align*}
From the point of view of mechanics, $R^*$ describes the evolution of $\tena{q}$ taking typically the conservative force (calculated from the free energy) as its argument.
To see this more clearly, consider the example in which $R$ is purely rate-independent.
The dual dissipation potential $R^*$ is the indicator function of the elastic domain $I_{\partial_{\dot{\tena{q}}} R(0)}$,
and hence $\partial_{\tena{\xi}} R^*$ is the normal cone of the elastic domain $\partial_{\dot{\tena{q}}} R(0)$.
Taking the conservative force as an argument, it evaluates whether this force lies in the elastic domain (and thus no evolution occurs) or on its boundary.
The evolution law is then $\dot{\tena q}(t) \in \partial R^*(-\tena\xi(t))$.

For the quadratic potential we have
\begin{align*}
    R(\dot{\tena{q}})
    =
    \frac{1}{2} \tenb{B}\dot{\tena{q}} \cdot \dot{\tena{q}},
    \quad
    \mathrm{D}_{\dot{\tena{q}}}R(\dot{\tena{q}})
    =
    \tenb{B}\dot{\tena{q}},
    \quad
    R^*(\tena{\xi})
    =
    \frac12
    \tenb{B}^{-1}\tena{\xi} \cdot \tena{\xi},
    \quad
    \mathrm{D}_{\tena{\xi}}R^*(\tena{\xi})=\tenb{B}^{-1}\tena{\xi},
\end{align*}
where $\tenb{B}$ is symmetric and positive definite.

The definition of the Legendre--Fenchel conjugate implies the Fenchel inequality $R(\dot{\tena{q}})+R^*(\tena{\xi}) \geq \tena{\xi} \cdot \dot{\tena{q}}$. Equality holds precisely when the rate and force are related by the subdifferential of $R$, or equivalently by that of $R^*$:
\begin{align} \label{eq:Fenchel}
    \tena{\xi}
    \in
    \partial_{\dot{\tena{q}}} R(\dot{\tena{q}})
    \Leftrightarrow
    \dot{\tena{q}}
    \in
    \partial_{\tena{\xi}} R^*(\tena{\xi})
    \Leftrightarrow
    R(\dot{\tena{q}}) + R^*(\tena{\xi})
    =
    \tena{\xi} \cdot \dot{\tena{q}}.
\end{align}

The notation $\partial_{\dot{\tena{q}}}R(\dot{\tena{q}})$ means that the subdifferential with respect to the rate variable is evaluated at $\dot{\tena{q}}$.

\FloatBarrier
\bibliographystyle{plainnat}
\bibliography{References}

\end{document}